\documentclass[13pt,reqno]{amsart}
\usepackage{amsmath,amsthm,amssymb,amsfonts,amscd}
\usepackage{mathrsfs}
\usepackage{bbm}
\usepackage{bbding}
\usepackage{graphicx,latexsym}
\usepackage{hyperref}\hypersetup{colorlinks=true, linkcolor=black}
\usepackage{geometry}
\usepackage{color}
\usepackage{xcolor}
\usepackage{picture,epic}
\usepackage{tikz}

\numberwithin{equation}{section}

\theoremstyle{plain}
\newtheorem{theorem}{Theorem}[section]
\newtheorem{lemma}[theorem]{Lemma}

\newtheorem{proposition}[theorem]{Proposition}

\theoremstyle{definition}

\theoremstyle{remark}

\renewcommand{\Re}{\operatorname{Re}}
\renewcommand{\Im}{\operatorname{Im}}

\newcommand{\supp}{\operatorname{supp}}
\newcommand{\GL}{\operatorname{GL}}
\newcommand{\SL}{\operatorname{SL}}
\newcommand{\sym}{\operatorname{Sym}}

\newcommand{\rad}{\operatorname{rad}}

\newcommand{\dd}{\mathrm{d}}
\newcommand{\dyadic}{\mathrm{dyadic}}

\newcommand{\eps}{\varepsilon}
\newcommand{\cM}{\mathcal M}
\newcommand{\cS}{\mathcal S}
\newcommand{\cT}{\mathcal T}
\newcommand{\cD}{\mathcal D}
\newcommand{\cP}{\mathcal P}
\newcommand{\cA}{\mathcal A}
\newcommand{\cH}{\mathcal H}
\newcommand{\wt}{\widetilde}
\makeatletter
\def\@tocline#1#2#3#4#5#6#7{\relax
  \ifnum #1>\c@tocdepth
  \else
    \par\addpenalty\@secpenalty\addvspace{#2}%
    \begingroup\hyphenpenalty\@M
    \@ifempty{#4}{%
      \@tempdima\csname r@tocindent\number#1\endcsname\relax
    }{%
      \@tempdima#4\relax
    }%
    \parindent\z@\leftskip#3\relax\advance\leftskip\@tempdima\relax
    \rightskip\@pnumwidth plus4em\parfillskip-\@pnumwidth
    #5\leavevmode\hskip-\@tempdima
      \ifcase #1
       \or\or\hskip1em\or\hskip2em\else\hskip3em\fi
      #6\nobreak\relax
    \hfill\hbox to\@pnumwidth{\@tocpagenum{#7}}\par
    \nobreak\endgroup
  \fi}
\makeatother

\begin{document}

\title[The second moment of Rankin--Selberg $L$-functions at special points]
{The second moment of Rankin--Selberg $L$-functions at special points}

\author{Liangxun Li}
\address{Mathematical Research Center\\ Shandong University \\ Jinan \\ Shandong 250100 \\China}
\email{lilxmath@163.com}

\date{}

\begin{abstract}
Let $F$ be a fixed Hecke--Maass cusp form for $\SL(d, \mathbb{Z})$ and let $\{\phi_j\}$ be an orthonormal Hecke basis of Maass cusp forms for $\SL(2, \mathbb{Z})$, with spectral parameters $t_j$.  We establish an upper bound for the second moment of Rankin--Selberg $L$-functions $L(1/2+it_j,F\times\phi_j)$ as $t_j$ ranges over a spectral interval. Our method provides streamlined proofs of the known results in degrees $3$ and $4$ and yields new nontrivial upper bounds for $d\geq5$.
\end{abstract}

\maketitle

\section{Introduction}
The study of moments of automorphic $L$-functions has received considerable attention in analytic number theory. In particular, spectral moments of $L$-functions play an important role in the study of subconvexity and nonvanishing problems. Let $F$ be a fixed Hecke--Maass cusp form on $\SL(d, \mathbb{Z})$ for an integer $d\geq 3$, and let $\{\phi_j\}_{j\geq 1}$ be an orthonormal Hecke basis of Maass cusp forms for $\SL(2,\mathbb Z)$, where the Laplace eigenvalue of $\phi_j$ is $1/4+t_j^2$. 
In this paper, we study the second moment of the Rankin--Selberg $L$-functions $L(s, F\times \phi_j)$ at the special point $1/2+it_j$ as $\phi_j$ ranges over the spectrum. 

The lower degree cases are substantially better understood.
The relevant analytic input goes back to the spectral large sieve and its special twisted variants.
Deshouillers and Iwaniec \cite{DeshouillersIwaniec} established one of the foundational spectral large sieve estimates to study Rankin–Selberg 
$L$-functions at the special spectral points. their work leads to an estimate of the shape
\begin{equation}\label{eqn:DIlargesieve}
 \sum_{t_j\leq T}
 \Big|\sum_{n\leq N}a_n\lambda_j(n)n^{-it_j}\Big|^2
 \ll_\varepsilon (NT)^\varepsilon(T^2+N^2)\sum_{n\leq N}|a_n|^2.
\end{equation}
A key feature of this inequality is the presence of the twist $n^{-it_j}$, which varies with the spectral parameter of $\phi_j$.
Jutila \cite{Jutila} subsequently developed further spectral large sieve inequalities and refinements of the same general mechanism.
Luo \cite{Luo95} obtained a stronger dependence on the length of the Dirichlet polynomial
\begin{equation}\label{eqn:Luolargesieve}
 \sum_{t_j\leq T}
 \Big|\sum_{n\leq N}a_n\lambda_j(n)n^{-it_j}\Big|^2
 \ll_\varepsilon (NT)^\varepsilon(T^2+T^{3/2}N^{1/2}+N^{5/4})\sum_{n\leq N}|a_n|^2.
\end{equation}
A decisive short-interval refinement was recently obtained by Qi \cite{Qi}:
\begin{equation}\label{eqn:Qi-large-sieve}
 \sum_{T\leq t_j\leq T+\Delta}
 \Big|\sum_{n\leq N}a_n\lambda_j(n)n^{-it_j}\Big|^2
 \ll_\varepsilon \Delta(N+T)(NT)^\varepsilon\sum_{n\leq N}|a_n|^2,
\end{equation} 
To bound the moments, the point $1/2+it_j$ is distinguished by a drop in the analytic conductor.  For fixed $F$ of degree $d$ and $T\leq t_j\leq 2T$,  the conductor of $L(1/2+it_j, F\times \phi_j)$ is of order $T^d$.
so that the associated Dirichlet polynomials in the approximate functional equation have length about $T^{d/2}$.
Hence the preceding inequality gives the essentially optimal mean-Lindelof bound when $d=1,2$:
\begin{equation}\label{eqn:lower-degree-bound}
\sum_{T\leq t_j\leq T+\Delta}
 \left|L\Big(\frac{1}{2}+it_j,F\times\phi_j\Big)\right|^2\ll_{F,\varepsilon} T^{1+\varepsilon}\Delta,  \quad 1\leq \Delta\leq T.
\end{equation}
The corresponding special values have also been studied through asymptotic formulas of moments and nonvanishing.
See e.g. Deshouillers--Iwaniec \cite{DeshouillersIwaniec}, Luo \cite{Luo93nonvanishingRS, Luo01nonvanishingRS, Luo12}, Xu \cite{Xu14}, Qi \cite{Qi25nonvanishing, Qi25nonvanishingRS}.

The first genuinely higher degree case is $d=3$. Young \cite{Young13} proved the mean-Lindel\"of bound on a long spectral interval:
\begin{equation}\label{eqn:YoungsecondmomentM}
\sum_{ t_j\leq T}\left|L\Big(\frac{1}{2}+it_j,F\times\phi_j\Big)\right|^2\ll_{F,\varepsilon} T^{2+\varepsilon}.
\end{equation}
Note that the approximate functional equation for $L(\frac12+it_j,F\times \phi_j)$ has length about $T^{3/2}$ when $t_j\asymp T,$ this already lies beyond the range in which a direct application of the spectral large sieve gives a Lindel\"of-consistent result.
In the same paper, he also obtained a sixth-moment estimate for the standard $\mathrm{GL}(2)$ $L$-functions at the correlated special points,
\begin{equation}\label{eqn:YoungsecondmomentM6}
\sum_{t_j\le T}\left|L\Big(\frac12+it_j, \phi_j\Big)\right|^6\ll_{\varepsilon} T^{2+\varepsilon},
\end{equation}
which was an important early example of an optimal order high moment in a spectral family at such special points.
More precisely, Qi \cite{Qi} subsequently sharpened Young's long interval result to the square-root scale. He showed that
\begin{equation}\label{eqn:QisecondmomentGL3}
\sum_{T\leq t_j\leq T+\sqrt{T}}\left|L\Big(\frac{1}{2}+it_j,F\times\phi_j\Big)\right|^2\ll_{F,\varepsilon} T^{3/2+\varepsilon}.
\end{equation}
The exponent $3/2$ is exactly the family size predicted by Weyl's law in an interval of length $\sqrt T.$ 
Consequently, the mean-Lindel\"of bound for all short interval of length larger than $\sqrt T.$

For $d=4$, Chandee and Li \cite{ChandeeLi} were the first to prove a Lindel\"of-consistent second moment bound for $\GL(4)\times\GL(2)$ Rankin--Selberg $L$-functions at the special points. They obtained
\begin{equation}\label{eqn:ChandeeLisecondmomentM}
\sum_{ t_j\leq T}\left|L\Big(\frac{1}{2}+it_j,F\times\phi_j\Big)\right|^2\ll_{F,\varepsilon} T^{2+\varepsilon},
\end{equation}
where $F$ is a fixed Hecke--Maass form on $\mathrm{SL}(4, \mathbb Z).$
Their proof uses the arithmetic structure of the degree four coefficients together with a carefully balanced treatment of the spectral off-diagonal terms,
including the $\GL(4)$ Voronoi summation formula and various large sieve inequalities.
Qi and Qiao \cite{QiQiao} recently gave an alternative proof of \eqref{eqn:ChandeeLisecondmomentM}.
The new proof is more direct and avoids both the Poisson summation step and the explicit detection of the Eisenstein--Kloosterman cancellation that appears in the earlier approach. Related degenerate degree $4$ moments were studied by Huang and Li \cite{HuangLi}, yielded an application of a variance estimate for the cubic moment of Eisenstein series.

In this paper, we focus on the second moment estimates for $F$ of arbitrary degree $d\geq3$.  To be precise, we give upper bounds of the following form
\begin{equation}\label{eqn:secondmomentM}
\cM_F(T,\Delta):=\sum_{T\leq t_j\leq T+\Delta}\left|L\Big(\frac{1}{2}+it_j,F\times\phi_j\Big)\right|^2,
\end{equation}
where $1\leq \Delta\leq T$ and $F$ is a fixed Hecke--Maass cusp form on $\SL(d, \mathbb{Z}).$  The main result of this paper is the following theorem.
\begin{theorem}\label{thm:main}
Let $d\geq 3$ be an integer, and let $F$ be an $\SL(d, \mathbb{Z})$ Hecke--Maass cusp form. Let $T\geq 1$, then, for any $1\leq \Delta\leq T$, we have
\begin{equation}\label{eqn:mainMbound}
 \cM_F(T,\Delta) \ll_{F,\varepsilon}T^\varepsilon\Big(T\Delta+T^{d/2}\Big).
\end{equation}
\end{theorem}

For $d=3$, Theorem \ref{thm:main} provides a Lindel\"of bound on average for $\Delta\geq \sqrt{T}$,  therefore recovers \eqref{eqn:QisecondmomentGL3}. 
For $d=4$, it gives  \eqref{eqn:ChandeeLisecondmomentM}.
For $d\geq 5$, Theorem \ref{thm:main} gives new bounds. The convexity bound given by $L(1/2+it_j, F\times \phi_j) \ll_{F,\varepsilon}T^{d/4+\varepsilon}$ is recovered in Theorem \ref{thm:main}. 

For $d\geq 4$, any improvements on the exponent $d/2$ will solve the subconvexity problem for $\GL(d)\times\GL(2)$
in the $\GL(2)$ spectral aspect over the conductor-dropping range, and also yields a non-trivial upper bound for the second integral moments.
Since the Eisenstein contribution associated to $ \cM_F(T,\Delta)$ is
\[
\Big|L\Big(\frac{1}{2},F\Big)\Big|^2\cdot\int_{T}^{T+\Delta}\Big|L\Big(\frac{1}{2}+2it,F\Big)\Big|^2\dd t.
\]
The method in this paper gives the bound for $\cM_F(T,\Delta)$ through the $\GL(1)$ hybrid second moment
\begin{equation}\label{eqn:hybrid-momentIntro}
 \mathfrak M_F(C, U):=\sum_{c\sim C}\,
 \sideset{}{^*}\sum_{\chi\, (\mathrm{mod}\,c)}
 \int_{-U}^U\left|L\left(\frac12+iu,F\times\chi\right)\right|^2\dd u.
\end{equation}
See the proof of Proposition \ref{prop:BoundP_mlarge} \S \ref{subsec:proofofprop3.2}. However, a stronger bound for $\mathfrak M_F(C,U)$ does not improve \eqref{eqn:mainMbound}, because the diagonal contribution already gives $T^{d/2}$. Any further improvement would require additional cancellation in the off-diagonal contribution after applying the trace formula.


\subsection*{Sketch of the proof }
The previous proofs for $d=3, 4$ combine the special twisted large sieve, the Voronoi summation formula, and the hybrid large sieve inequality; see, for example, \cite{Young13, ChandeeLi, Qi, QiQiao}. Here we present a new way to prove Theorem \ref{thm:main}
and describe the initial steps of the general argument. The generic approximate functional equation gives
\begin{equation}\label{eqn:Genericfeq}
L(1/2+it_j, F\times \phi_j)\approx \sum_{n\sim T^{d/2}}\frac{A_F(n)}{\sqrt{n}}\lambda_j(n)n^{-it_j}.
\end{equation}
Then, applying Qi's special twisted large sieve (Theorem \ref{thm:special-LS}), we find that the diagonal contribution of $\cM_F(T,\Delta)$ is $O_F(T^{1+\varepsilon}\Delta)$, while the dyadic piece of the off-diagonal contribution becomes roughly
\begin{equation}\label{eqn:offdigonalSketch}
\frac{\Delta T}{QC}\sum_{q\sim Q}
 \int_{t\sim \frac{1}{\Delta}}
 \sum_{c\sim C}\,
 \sideset{}{^*}\sum_{\alpha\, (\mathrm{mod}\,c)}
 \left|\sum_{n\sim T^{d/2}}\frac{A_F(n)}{\sqrt{n}}e\left(\frac{\alpha n}{c}\right)
 e\left(\frac{nt}{cq}\right)\right|^2\dd t,
\end{equation}
where $Q, C$ are dyadic parameters satisfying $QC\ll T^{d/2-1}$. Our goal is to bound it by $T^{d/2}.$

Using Young's hybrid large sieve inequality \eqref{eqn:YoungLS} directly, it is bounded by 
\begin{equation}\label{eqn:BoundusingLSdirectly}
\frac{\Delta T}{QC}\sum_{q\sim Q}\left(\frac{C^2}{\Delta}+CQ\right)\ll TC+\Delta TQ.
\end{equation}
Hence if $Q\leq T^{d/2-1}/\Delta$, it is bounded by $T^{d/2}.$

On the other hand, 
we turn the additive characters modulo $c$ in \eqref{eqn:offdigonalSketch} into Dirichlet characters. The off-diagonal term becomes roughly
\[
\frac{\Delta T}{QC}\sum_{q\sim Q}
 \int_{t\sim \frac{1}{\Delta}}
 \sum_{c\sim C}\,
 \sideset{}{^*}\sum_{\chi\, (\mathrm{mod}\,c)}
 \left|\sum_{n\sim T^{d/2}}\frac{A_F(n)}{\sqrt{n}}\chi(n)
 e\left(\frac{nt}{cq}\right)\right|^2\dd t.
\]
The primitive conductor of $\chi$ is actually a divisor of $c$; for heuristic purposes, we write it as $c$. Then we can convert the analytic additive part $e(\frac{nt}{cq})$ into a multiplicative twist $(\frac{nt}{cq})^{iu}$ by Mellin inversion and turn the $n$-sum into the twisted $L$-function. 
In practice, we need to deal with the Dirichlet series
\[
 D_{m,h}(s,\chi)
 =\sum_{n\ge1}\frac{A_F(1,\cdots,1,m,hn)\chi(n)}{n^s}, \qquad \Re(s)\gg 1,
\]
see \S \ref{sec:DirichletSeries}. Generically, $D_{m,h}(s,\chi)\approx  L(s,F\times \chi)$ for $\Re(s)\geq 1/2.$
Therefore we have
\begin{align*}
\sum_{n\sim T^{d/2}}\frac{A_F(n)}{\sqrt{n}}\chi(n)e\left(\frac{nt}{cq}\right)&\approx
\int_{|u|\ll \frac{T^{d/2}}{CQ\Delta}}\left(\int_{x\sim T^{d/2}}e\Big(\frac{xt}{cq}\Big)x^{iu}\frac{\dd x}{x}\right)L\Big(\frac{1}{2}+iu, F\times \chi\Big)\dd u \\
&\approx \int_{x\sim T^{d/2}}e\Big(\frac{xt}{cq}\Big)\left(\int_{|u|\ll \frac{T^{d/2}}{CQ\Delta}} x^{iu-1}L\Big(\frac{1}{2}+iu, F\times \chi\Big)\dd u\right)\dd x.
\end{align*}
Here the truncation $|u|\ll \frac{T^{d/2}}{CQ\Delta}$ comes from the analysis of the oscillatory integral of $x$.
Followed by the Plancherel argument of the Fourier type and the Mellin type, we have
\begin{align*}
\frac{1}{1/\Delta}\int_{t\sim \frac{1}{\Delta}}\left|\sum_{n\sim T^{d/2}}\frac{A_F(n)}{\sqrt{n}}\chi(n)
 e\left(\frac{nt}{cq}\right)\right|^2\dd t
&\lessapprox CQ\Delta \int_{x\sim T^{d/2}}\left|\int_{|u|\ll \frac{T^{d/2}}{CQ\Delta}} x^{iu-1}L\Big(\frac{1}{2}+iu, F\times \chi\Big)\dd u \right|^2\dd x\\
&\lessapprox\frac{1}{\frac{T^{d/2}}{CQ\Delta}}\int_{|u|\ll \frac{T^{d/2}}{CQ\Delta}}
 \left|L\Big(\frac{1}{2}+iu, F\times \chi\Big)\right|^2\dd u.
\end{align*}
The key step in the proof is thus reduced to a second moment estimate of $L$-functions over the $\GL(1)$ hybrid family; see the proof of Proposition \ref{prop:BoundP_mlarge} and \S \ref{sec:hybridmoment}.
Hence we arrive at
\[
\frac{\Delta }{T^{d/2-1}}\sum_{q\sim Q}
\int_{|u|\ll \frac{T^{d/2}}{CQ\Delta}}
 \sum_{c\sim C}\,
 \sideset{}{^*}\sum_{\chi\, (\mathrm{mod}\,c)}
 \left|L\Big(\frac{1}{2}+iu, F\times \chi\Big)\right|^2\dd u.
\]
By using the bound \eqref{eqn:BoundMhybrid}, the contribution from the large-$q$ range is at most
\[
\frac{\Delta }{T^{d/2-1}}\sum_{q\sim Q}\left(C^2\cdot \frac{T^{d/2}}{CQ\Delta}+\Big(C\cdot\frac{T^{d/2}}{CQ\Delta}\Big)^{d/2}\right)
\ll TC+\frac{T^{\frac{d^2-2d+4}{4}}}{(Q\Delta)^{d/2-1}}.
\]
If $Q>T^{d/2-1}/\Delta$, it is bounded by $T^{d/2}$. Combining \eqref{eqn:BoundusingLSdirectly} completes the proof.


\subsection*{Structure of the paper and notations}
The paper is organized as follows. In \S \ref{sec:prel}, we recall the special twisted spectral large sieve, the associated $L$-functions, the required
Rankin--Selberg coefficient estimates, and the hybrid second moment for Dirichlet twists of $F$. 
In \S \ref{sec:boundingL}, we give the proof of Theorem \ref{thm:main}. In \S \ref{sec:DirichletSeries},
we analyze the auxiliary Dirichlet series $D_{m,h}(s, \chi)$ in the proof argument.

Throughout the paper, $\varepsilon$ is an arbitrarily small positive number and $A$ is an arbitrarily large positive number,
all of them may be different at each occurrence. As usual $e(x)=e^{2\pi i x}$. We also use the standard Landau and Vinogradov notations \( O(\cdot) \), \(\ll\),  \(\gg\), $\asymp$ and $\sim$. Specifically, we express \( X \ll Y \), \( X = O(Y) \), or \( Y \gg X \) when there exists a constant \( C \) such that \( |X| \leq CY \). If the constant $C=C_s$ depends on some object $s$, we write $X=O_s(Y)$ or $X\ll_s Y$.
We use \( X \asymp Y \) to denote that $c_1Y\leq X\leq c_2Y$ for some positive constant $c_1, c_2$. And  $X\sim Y$  denotes that $Y\leq X<2Y$.

\section{Preliminaries}\label{sec:prel}
We briefly introduce the central tools in this paper, including the special twisted large sieve and the theory of the relevant $L$-functions.
\subsection{The special twisted large sieve}
Let $1\leq \Delta\leq T$. Define the weight function
\begin{equation}\label{eqn:weighth}
h_{T,\Delta}(t):=\exp\Big(-\frac{(t-T)^2}{\Delta^2}\Big)+\exp\Big(-\frac{(t+T)^2}{\Delta^2}\Big).
\end{equation}
For a sequence $\cA=\{a_n\}$ supported on $n\asymp N$, define
\begin{align}
 S(\cA)&=\sum_j\omega_jh_{T,\Delta}(t_j)
 \left|\sum_{n\asymp N}a_n\lambda_j(n)n^{-it_j}\right|^2,
 \label{eqn:S-large-sieve}\\
 T(\cA)&=\frac1\pi\int_{-\infty}^{\infty}\omega(t)h_{T,\Delta}(t)
 \left|\sum_{n\asymp N}a_n\sigma_{-2it}(n)\right|^2\dd t,
 \label{eqn:E-large-sieve}
\end{align}
where
\[
\omega_j=\frac{2\pi}{L(1, \sym^2\phi_j)},\qquad
\omega(t)=\frac{1}{|\zeta(1+2it)|^2}.
\]
We use the following form of the special twisted spectral large sieve; see \cite{Qi}.

\begin{theorem}\label{thm:special-LS}
Fix $\varepsilon>0$ and suppose that $T^\varepsilon\leq\Delta\leq T^{1-\varepsilon}$. For every finitely supported complex sequence $\cA$, there are nonnegative quantities $D(\cA)$ and $P(\cA)$ such that
\begin{equation}\label{eqn:special-LS-decomposition}
 S(\cA)+T(\cA)\ll D(\cA)+P(\cA),
\end{equation}
where, for every fixed $A>0$,
\begin{equation}\label{eqn:diagonal-LS}
 D(\cA)\ll_{\varepsilon,A}\left(\Delta T+N^{3/2+\varepsilon}T^{-A}\right)\sum_{n\asymp N}|a_n|^2,
\end{equation}
and
\begin{align}\label{eqn:offdiag-additive}
P(\cA)\ll{}&\Delta T\sum_{q\ll N/T}\frac1q
 \int_{-\Delta^\eps/\Delta}^{\Delta^\eps/\Delta}
 \sum_{c\ll N/(Tq)}\frac1c\,
 \sideset{}{^*}\sum_{\alpha\, (\mathrm{mod}\,c)}
 \left|\sum_{n\asymp N}a_ne\left(\frac{\alpha n}{c}\right)
 e\left(\frac{nt}{cq}\right)\right|^2\dd t.
\end{align}
\end{theorem}

\begin{lemma}\label{lemma:PADirichlettwist}
Let the integer $c\geq 1$ and real number $N\geq 1$. Then for any sequence $\{b_n\},$ we have
\begin{equation}\label{eqn:addtomulti}
\frac{1}{c}\,
 \sideset{}{^*}\sum_{\alpha\, (\mathrm{mod}\,c)}
 \left|\sum_{n\asymp N}b_ne\left(\frac{\alpha n}{c}\right)\right|^2
 \leq \frac{1}{\varphi(c)}\sum_{kr=c}\frac{\sigma_1(r)}{r}
 \sum_{h\mid r}h
 \sideset{}{^*}\sum_{\chi\, (\mathrm{mod}\,k)}
 \left|\sum_{n\asymp N/h} b_{hn}\chi(n)\right|^2.
\end{equation}
Hence we can bound $P(\cA)$ by
\begin{align}\label{eqn:offdiag-multiplicative}
\Delta T\sum_{q\ll N/T}\frac1q
 \int_{-\Delta^\eps/\Delta}^{\Delta^\eps/\Delta}
 \sum_{c\ll N/(Tq)}\frac{1}{\varphi(c)}\sum_{kr=c}\frac{\sigma_1(r)}{r}
 \sum_{h\mid r}h
 \sideset{}{^*}\sum_{\chi\, (\mathrm{mod}\,k)}
 \left|\sum_{n\asymp N/h} a_{hn}\chi(n)e\left(\frac{h nt}{cq}\right)\right|^2\dd t.
\end{align}
\end{lemma}

In the proof of Theorem \ref{thm:main}, we shall split the bound for $\cP(\cA)$ into two parts: bounds for sum of small $q$ and large $q$.
We  will use additive type bound \eqref{eqn:offdiag-additive} for small $q$ part,
and multiplicative type bound\eqref{eqn:offdiag-multiplicative} for large $q$ part. 

\begin{proof}
For the $n$-sum in the left hand side of \eqref{eqn:addtomulti}, writing $n=mh$ with $h=(n, c)$, we have
\begin{align}\label{eqn:sumaddtomulti}
\sum_{n\asymp N}b_ne\left(\frac{\alpha n}{c}\right)
&=\sum_{h\mid c}\sum_{\substack{m\asymp N/h\\(m,\,c/h)=1}}b_{mh}e\left(\frac{\alpha m}{c/h}\right)
=\sum_{h\mid c}{\sideset{}{^*}\sum_{\ell\, (\mathrm{mod}\,\frac{c}{h})}}e\left(\frac{\alpha \ell}{c/h}\right)
\sum_{\substack{m\asymp N/h\\m\equiv\ell\, (\mathrm{mod}\,c/h)}}b_{mh}\nonumber\\
&=\sum_{h\mid c}{\sideset{}{^*}\sum_{\ell\, (\mathrm{mod}\,\frac{c}{h})}}e\left(\frac{\alpha \ell}{c/h}\right)
\frac{1}{\varphi\big(\frac{c}{h}\big)}\sum_{\psi\, (\mathrm{mod}\,\frac{c}{h})}\overline{\psi(\ell)}\sum_{m\asymp N/h}b_{mh}\psi(m)\nonumber\\
&=\sum_{h\mid c}\frac{1}{\varphi\big(\frac{c}{h}\big)}\sum_{\psi\, (\mathrm{mod}\,\frac{c}{h})}\tau(\overline{\psi})\psi(\alpha)\sum_{m\asymp N/h}b_{mh}\psi(m).
\end{align}
Suppose that a character $\psi$ modulo $c/h$ is induced by a primitive
character $\chi$ modulo $k$. Since $k\mid c/h$, write
$\frac{c}{h}=k\rho$. Let $r=h\rho$. Then we have $c=kr$, $h\mid r$, and $\rho=r/h$.
The Gauss sum of the induced character satisfies
\begin{equation}\label{eqn:induced-Gauss-sum}
 \tau(\overline{\psi})
 =\mu\left(\frac{r}{h}\right)\overline{\chi}\left(\frac{r}{h}\right)\tau_k(\overline{\chi}).
\end{equation}
Collecting the characters having the same primitive conductor, \eqref{eqn:sumaddtomulti} becomes
\begin{align*}
\sum_{n\asymp N}b_ne\left(\frac{\alpha n}{c}\right)
=\sum_{kr=c}\,\sideset{}{^*}\sum_{\chi\,(\mathrm{mod}\,k)}
\tau_k(\overline{\chi})\chi(\alpha)\sum_{h\mid r}
\frac{\mu(r/h)\overline{\chi}(r/h)}{\varphi(kr/h)}
\sum_{\substack{n\asymp N/h\\(n,\,r/h)=1}}b_{hn}\chi(n).
\end{align*}
For $h\mid r$, M\"obius inversion gives
\begin{align*}
\sum_{\substack{n\asymp N/h\\(n,\,r/h)=1}}b_{hn}\chi(n)
=\sum_{d\mid r/h}\mu(d)\chi(d)
\sum_{n\asymp N/(hd)}b_{hdn}\chi(n).
\end{align*}
Writing $j=hd$, the coefficient of
$\sum_{n\asymp N/j}b_{jn}\chi(n)$ in the resulting divisor sum is
\begin{align*}
\sum_{h\mid j}
\frac{\mu(r/h)\overline{\chi}(r/h)\mu(j/h)\chi(j/h)}{\varphi(kr/h)}
=\frac{j\mu(r/j)\overline{\chi}(r/j)}{\varphi(kr)}.
\end{align*}
In fact, both sides vanish unless $\mu(r/j)\chi(r/j)\neq 0$; in the remaining case,
\begin{align*}
\sum_{h\mid j}
\frac{\mu(r/h)\overline{\chi}(r/h)\mu(j/h)\chi(j/h)}{\varphi(kr/h)}
&=\mu(r/j)\overline{\chi}(r/j)
\sum_{\substack{d\mid j\\(d,\,kr/j)=1}}\frac{\mu(d)^2}{\varphi(krd/j)}\\
&=\frac{j\mu(r/j)\overline{\chi}(r/j)}{\varphi(kr)}.
\end{align*}
Consequently,
\begin{align}\label{eqn:additive-primitive-expansion}
\sum_{n\asymp N}b_ne\left(\frac{\alpha n}{c}\right)
=\frac{1}{\varphi(c)}\sum_{kr=c}\,\sideset{}{^*}\sum_{\chi\,(\mathrm{mod}\,k)}
\tau_k(\overline{\chi})\chi(\alpha)\sum_{h\mid r}
h\mu(r/h)\overline{\chi}(r/h)
\sum_{n\asymp N/h}b_{hn}\chi(n).
\end{align}
By the orthogonality of the characters induced to modulus $c$,
together with the uniqueness of the primitive conductor and the identity
$|\tau_k(\overline{\chi})|^2=k$, we obtain
\begin{align*}
\frac{1}{c}\,\sideset{}{^*}\sum_{\alpha\,(\mathrm{mod}\,c)}
\left|\sum_{n\asymp N}b_ne\left(\frac{\alpha n}{c}\right)\right|^2
=\frac{1}{\varphi(c)}\sum_{kr=c}\frac{1}{r}
\sideset{}{^*}\sum_{\chi\,(\mathrm{mod}\,k)}
\left|\sum_{h\mid r}h\mu(r/h)\overline{\chi}(r/h)
\sum_{n\asymp N/h}b_{hn}\chi(n)\right|^2.
\end{align*}
By the Cauchy--Schwarz inequality,
\begin{align*}
\left|\sum_{h\mid r}h\mu(r/h)\overline{\chi}(r/h)
\sum_{n\asymp N/h}b_{hn}\chi(n)\right|^2
&\leq\left(\sum_{h\mid r}h\left|\mu(r/h)\chi(r/h)\right|^2\right)\left(\sum_{h\mid r}h\left|\sum_{n\asymp N/h}b_{hn}\chi(n)\right|^2\right)\\
&\leq\sigma_1(r)
\sum_{h\mid r}h\left|\sum_{n\asymp N/h}b_{hn}\chi(n)\right|^2.
\end{align*}
Combining the above bounds, we obtain \eqref{eqn:addtomulti}.
Finally, by taking $b_n=a_n e(\frac{nt}{cq})$ in \eqref{eqn:offdiag-additive} and applying \eqref{eqn:addtomulti}, we obtain the stated bound for $P(\cA)$ in \eqref{eqn:offdiag-multiplicative}.
\end{proof}

We shall also use the following large sieve inequality in two dimensional blocks. Note that when $M=1$, it corresponds \eqref{eqn:Qi-large-sieve}.
\begin{lemma}\label{lemma:LS2dim}
Let $1\leq \Delta\leq T$ and $M, N\geq 1$. Then for any sequence $\{b_{m, n}\}$ with $m\asymp M$ and $n\asymp N$, we have
\begin{equation}
\sum_{T\leq t_j\leq T+\Delta}\left|\mathop{\sum\sum}_{m\asymp M, n\asymp N}b_{m, n}\lambda_j(n)(m^2n)^{-it_j}\right|^2
\ll_\varepsilon (TMN)^\eps(T+N)(\Delta+M)\mathop{\sum\sum}_{m\asymp M, n\asymp N}|b_{m, n}|^2.
\end{equation}
\end{lemma}
\begin{proof}
Let $c_1<c_2$ be two constants such that $b_{m, n}=0$ for $m^2n\not\in (c_1M^2N, c_2M^2N).$ We define
\[
 B_j(x,u):=\mathop{\sum\sum}_{\substack{m\asymp M,\ n\asymp N\\m^2n\le x}}b_{m,n}\lambda_j(n)(m^2n)^{-iu}.
\]
Hence $B_j(c_1M^2N, u)=0$ and 
\[
B_j(c_2M^2N, u)=\mathop{\sum\sum}_{m\asymp M, n\asymp N}b_{m, n}\lambda_j(n)(m^2n)^{-iu}.
\]
For $t_j\le u\le t_j+1$, partial summation in $m^2n$ gives
\[
 B_j(c_2M^2N,t_j)=(c_2M^2N)^{i(u-t_j)} B_j(c_2M^2N,u)-i(u-t_j)\int_{c_1 M^2N}^{c_2M^2N}B_j(x,u)x^{i(u-t_j)}\frac{\dd x}{x}.
\]
Since $|u-t_j|\le 1$ and $\int_{c_2M^2N}^{c_1M^2N}dx/x\ll 1$,
Cauchy--Schwarz gives
\[
 |B_j(c_2M^2N,t_j)|^2\ll |B_j(c_2M^2N,u)|^2+\int_{c_1M^2N}^{c_2M^2N}|B_j(x,u)|^2\frac{\dd x}{x}.
\]
Integrate over $t_j\le u\le t_j+1$ and sum over
$T\le t_j\le T+\Delta$. Changing the order of summation and integration
and using the bounded mass of $dx/x$, we obtain
\begin{align*}
 \sum_{T\le t_j\le T+\Delta}|B_j(c_2M^2N,t_j)|^2
 &\ll  \sum_{T\le t_j\le T+\Delta}\int_{t_j\le u\le t_j+1}\left(|B_j(c_2M^2N,u)|^2+\int_{c_1M^2N}^{c_2M^2N}|B_j(x,u)|^2\frac{dx}{x}\right)\dd u\\
 &\ll  \int_{T\leq u\le T+\Delta+1}\left(\sum_{\substack{T\le t_j\le T+\Delta\\u-1\le t_j\le u}}|B_j(c_2M^2N,u)|^2+\int_{c_1M^2N}^{c_2M^2N}|B_j(x,u)|^2\frac{dx}{x}\right)\dd u\\
 &\ll \sup_{c_1M^2N\le x\le c_2M^2N}\int_T^{T+\Delta+1}\sum_{\substack{T\le t_j\le T+\Delta\\u-1\le t_j\le u}}|B_j(x,u)|^2\dd u .
\end{align*}
For fixed $x,u$, the inner spectral interval has length at most one.
Moreover, the coefficient of $\lambda_j(n)$ in $B_j(x,u)$ equals
\[
 n^{-iu}\sum_{\substack{m\asymp M\\ m^2n\le x}} b_{m,n}m^{-2iu}
\]
and is independent of $j$. Applying the spectral large sieve, we therefore obtain
\[
\begin{aligned}
 \sum_{T\le t_j\le T+\Delta}|B_j(c_2M^2N,t_j)|^2
 &\ll_{\varepsilon}(TN)^\varepsilon(T+N)\sup_{c_1M^2N\le x\le c_2M^2N}\sum_{n\asymp N}
\int_T^{T+\Delta+1}\Big|\sum_{\substack{m\asymp M\\m^2n\le x}}b_{m,n}m^{-2iu}\Big|^2\dd u.
\end{aligned}
\]
Then changing variable $u=t/2+T$ and using mean value theorem, we have
\[
\int_T^{T+\Delta+1}\Big|\sum_{\substack{m\asymp M\\m^2n\le x}}b_{m,n}m^{-2iu}\Big|^2\dd u 
\ll \int_{0}^{2\Delta+2}\Big|\sum_{\substack{m\asymp M\\m^2n\le x}}b_{m,n}m^{-2iT}m^{-it}\Big|^2\dd t
\ll (\Delta+M)\sum_{\substack{m\asymp M\\m^2n\le x}}|b_{m,n}|^2.
\]
This gives
\[
  \sum_{T\le t_j\le T+\Delta}|B_j(c_2M^2N,t_j)|^2
 \ll_\varepsilon (TMN)^\varepsilon(T+N)(\Delta+M)\mathop{\sum\sum}_{m\asymp M, n\asymp N}|b_{m,n}|^2,
\]
as claimed.
\end{proof}

\subsection{The $\SL(d, \mathbb{Z})$ Hecke--Maass cusp forms and their $L$-functions}
We refer the reader to Goldfeld's book \cite{Goldfeld} on the theory of general $\SL(d, \mathbb{Z})$ Maass forms and its Rankin--Selberg theory.

Let $F$ be a Hecke--Maass cusp form for $\SL(d, \mathbb{Z})$ with spectral parameters $\mu_k$ $(1\leq k\leq d)$, and let $\phi_j$ be a Hecke--Maass cusp form for $\SL(2, \mathbb{Z})$ with spectral parameters $\pm t_j$.
For $\Re s$ sufficiently large,  the Rankin--Selberg $L$-function associated to $F$ and $\phi_j$ is defined by
\begin{equation}\label{eqn:GLd-GL2-series}
L(s,F\times\phi_j)=\sum_{m,n\ge1}\frac{A_F(1,\cdots,1,m,n)\lambda_j(n)}{(m^2n)^s}.
\end{equation}
Here $A_F(\cdot)$ and $\lambda_j(\cdot)$ denote the normalized Fourier--Whittaker coefficients of $F$ and the Hecke eigenvalues of $\phi_j$, respectively.
It agrees with the Euler product factorization
\begin{equation}\label{eqn:GLd-GL2-euler}
L(s,F\times\phi_j)=\prod_{p}\left(\prod_{k=1}^d\prod_{\ell=1}^2\left(1-\alpha_{F,k}(p)\overline{\alpha_{j,\ell}(p)}p^{-s}\right)^{-1}\right),
\end{equation}
where $\alpha_{F,k}(p)$ and $\alpha_{j,\ell}(p)$ are defined by the Euler products of their respective $L$-functions:
\begin{align}\label{eqn:GLdandGL2-euler}
L(s,F)&=\sum_{n\ge1}A_F(1,\cdots,1,n)n^{-s}=\prod_{p}\left(\prod_{k=1}^d\left(1-\alpha_{F,k}(p)p^{-s}\right)^{-1}\right),\\
L(s,\phi_j)&=\sum_{n\ge1}\lambda_j(n)n^{-s}=\prod_{p}\left(\prod_{\ell=1}^2\left(1-\alpha_{j,\ell}(p)p^{-s}\right)^{-1}\right).
\end{align}
It is known that
\begin{equation}\label{eqn:Ramanujanbound}
|\alpha_{F,k}(p)|\leq p^{\theta_d}.
\end{equation}
Here $\theta_d$ denotes an admissible exponent; we may take, by \cite{Kim}, $\theta_2=\frac{7}{64}$, by \cite{BlomerBrumley}, $\theta_3=\frac{5}{14}$, $\theta_4=\frac{9}{22}$, and by \cite{LRS}, $\theta_d=\frac{1}{2}-\frac{1}{d^2+1}$ for $d\geq5$.
The generalized Ramanujan conjecture at the finite places (GRC) asserts that $\theta_d=0$, which implies
\[
|A_F(1,\ldots,1,n)|\leq \tau_d(n)\ll_{d,\varepsilon}n^\varepsilon,
\]
where $\tau_d$ is the $d$-fold divisor function.
The completed Rankin--Selberg $L$-function can be written as
\begin{align}
\label{eqn:completed-RS}
 \Lambda(s,F\times\phi_j)&=\gamma(s, F\times \phi_j)L(s,F\times\phi_j),\\
\label{eqn:completed-gamma}
 \gamma(s, F\times\phi_j)&=\prod_{k=1}^d\Gamma_{\mathbb R}(s+\mu_k+\kappa_j+it_j)\Gamma_{\mathbb R}(s+\mu_k+\kappa_j-it_j),
\end{align}
where $\Gamma_{\mathbb R}(s)=\pi^{-s/2}\Gamma(s/2)$ and $\kappa_j=0$ or $1$ according as $\phi_j$ is even or odd.
It is a entire function and satisfies the functional equation
\begin{equation}\label{eqn:functionalequation}
 \Lambda(s,F\times\phi_j)=\varepsilon_{F, j}\Lambda(1-s,\widetilde{F}\times\phi_j),
\end{equation}
where $\varepsilon_{F,j}$ is a complex number with $|\varepsilon_{F,j}|=1$.

\subsubsection{Approximate functional equation}
\begin{lemma}\label{lemma:AFE}
Let $T\leq t_j\leq2T$. For every $A>0$, there are smooth functions $W_{\ell,v}$ ($\ell=1, 2$) and supported in $[1/2,2]$, satisfying
\[
 y^rW_{\ell ,v}^{(r)}(y)\ll_{r,\varepsilon}T^\varepsilon,
 \qquad |v|\leq T^\varepsilon,
\]
such that
\begin{align}
\left|L\left(\frac12+it_j,F\times\phi_j\right)\right|^2\ll{}&T^\varepsilon
\sum_{\pm}\sum_{M^2N\ll T^{d/2+\varepsilon}}^{\mathrm{dyadic}}\int_{|v|\leq T^\varepsilon}
\left|\sum_{m,n\geq1}\frac{A_{F_\pm}(1,\cdots,1,m,n)\lambda_j(n)}{m\sqrt n}\right.\nonumber\\[-2mm]
&\left.\hspace{5em}\times(m^2n)^{\mp it_j}W_{2,v}\left(\frac{m}{M}\right)W_{1,v}\left(\frac{n}{N}\right)\right|^2\dd v+O_A(T^{-A}),
\label{eqn:AFE-dyadic}
\end{align}
where $F_+=F$ and $F_-=\widetilde F$.
\end{lemma}

\begin{proof}
The standard approximate functional equation \cite[Theorem~5.3]{IwaniecKowalski} gives
\[
L\left(\frac12+it_j,F\times\phi_j\right)=\sum_{\pm}
\sum_{M, N\geq 1}^{\mathrm{dyadic}}\sum_{m,n\geq1}
\frac{A_{F_\pm}(1,\cdots,1,m,n)\lambda_j(n)}{(m^2n)^{1/2\pm it_j}}
W\left(\frac{m}{M}\right)W\left(\frac{n}{N}\right)V_{\pm,F}(m^2n,t_j),
\]
where
\begin{align*}
V_{+,F}(y,t_j)
&=\frac{1}{2\pi i}\int_{(3)}
\frac{\gamma(1/2+it_j+u,F\times\phi_j)}{\gamma(1/2+it_j,F\times\phi_j)}
 e^{u^2}y^{-u}\frac{\dd u}{u},\\
V_{-,F}(y,t_j)
&=\varepsilon_{F,j}\frac{\gamma(1/2-it_j,\widetilde F\times\phi_j)}{\gamma(1/2+it_j,F\times\phi_j)}
\frac{1}{2\pi i}\int_{(3)}
\frac{\gamma(1/2-it_j+u,\widetilde F\times\phi_j)}{\gamma(1/2-it_j,\widetilde F\times\phi_j)}
 e^{u^2}y^{-u}\frac{\dd u}{u}.
\end{align*}
Here we use a smooth dyadic partition $\sum_{X}^{\mathrm{dyadic}}W(\frac{x}{X})=1$ for all $x\geq 1$ and $W$ is smooth and compactly supported in $[1/2,2]$ with bounded derivatives. 

By shifting the integral line in $V_{\pm}$ far to the right,  using Stirling 's formula, the contribution of $M^2N>T^{d/2+\varepsilon}$ is small, say $O_A(T^{-A})$. 
When $M^2N\ll T^{d/2+\varepsilon}$, we shift the integral line to $\Re(u)=\varepsilon$. Due to the rapidly decay of $e^{u^2}$ as $\Im(u)$ large, we can truncate the $u$-integral in the region $|\Im(u)|\leq T^{\varepsilon}$. Then exchanging the order of summations and integral, using Stirling 's formula to bound the $\Gamma$-factors by $T^\varepsilon$, $L(1/2+it_j,F\times\phi_j)$ is bounded by
\begin{equation*}
 T^\varepsilon
\sum_{\pm}\sum_{M^2N\ll T^{d/2+\varepsilon}}^{\mathrm{dyadic}}\int_{|\nu|\leq T^\varepsilon}\left|\sum_{m, n\geq 1}\frac{A_{F_\pm}(1,\cdots,1,m,n)\lambda_j(n)}{(m^2n)^{1/2\pm it_j+i\nu+\varepsilon}}W\left(\frac{m}{M}\right)W\left(\frac{n}{N}\right)\right|\dd \nu+O_A(T^{-A}).
\end{equation*}
Let $W_{1, v}(x)=W(x)x^{-iv-\varepsilon}$ and $W_{2, v}(x)=W(x)x^{-i2v-2\varepsilon}$, using the Cauchy--Schwarz inequality completes the proof.
\end{proof}

\subsubsection{Second moment for the Fourier coefficients}
The Fourier coefficient $A_F(1,\ldots,1,m,n)$ is multiplicative in the variables $m$ and $n$. In particular, by \eqref{eqn:A-two-index-alpha-relation} and \eqref{eqn:h-local-bound},
for $a, b\geq 1$ and prime $p$,
\begin{equation}\label{eqn:BoundApab}
|A_F(1, \cdots, 1, p^a, p^b)|\ll (a+1)^{d-1}(a+b+1)^{d-1}p^{2a\theta_d}p^{b\theta_d}.
\end{equation}
Hence we have the individual bound
\begin{equation}\label{eqn:BoundAmn}
|A_F(1, \cdots, 1, m, n)|\ll \tau(m)^{d-1}\tau(mn)^{d-1}m^{2\theta_d}n^{\theta_d}.
\end{equation}

For a general higher degree Hecke--Maass cusp form, we use an unconditional $\ell^2$-norm bound of the following type.

\begin{lemma}\label{lemma:RamanujanBoundonAverage}
For $Y\geq 1$, we have
\begin{equation}\label{eqn:AverageRamanujan}
\sum_{m^2n\leq  Y}|A_F(1,\cdots, 1, m, n)|^2\ll_{F, \varepsilon}Y^{1+\varepsilon}.
\end{equation}
\end{lemma}
\begin{proof}
By the Rankin--Selberg theory for $\GL(d)\times\GL(d)$, see \cite[\S 12.1]{Goldfeld} and \cite{JPS83}, one has, for
$\Re s>1$,
\begin{equation}\label{eqn:full-RS-coefficient-series}
 \frac{L(s,F\times\widetilde F)}{\zeta(ds)}
=\sum_{n_1,\cdots,n_{d-1}\geq1}
\frac{|A_F(n_1,\cdots,n_{d-1})|^2}{(n_1^{d-1}n_2^{d-2}\cdots n_{d-2}^{2}n_{d-1})^s}.
\end{equation}
All coefficients in the Dirichlet series on the right hand side are nonnegative.  Taking
\[
n_1=\cdots=n_{d-3}=1, \qquad n_{d-2}=m,\qquad n_{d-1}=n,
\]
we obtain
$n_1^{d-1}n_2^{d-2}\cdots n_{d-2}^{2}n_{d-1}=m^2n.$
Consequently,
\begin{align*}
\sum_{\substack{m,n\geq1\\m^2n\leq Y}}
&|A_F(1,\cdots,1,m,n)|^2
\leq Y^{1+\varepsilon}
\sum_{m,n\geq1}\frac{|A_F(1,\cdots,1,m,n)|^2}{(m^2n)^{1+\varepsilon}}\\
&\leq Y^{1+\varepsilon}\sum_{n_1,\cdots,n_{d-1}\geq1}
\frac{|A_F(n_1,\ldots,n_{d-1})|^2}{(
     n_1^{d-1}\cdots n_{d-2}^{2}n_{d-1})^{1+\varepsilon}}
=Y^{1+\varepsilon}\frac{L(1+\varepsilon,F\times\widetilde F)}{\zeta(d(1+\varepsilon))}\ll_{F,\varepsilon}Y^{1+\varepsilon}.
\end{align*}
This completes the proof.
\end{proof}

For $d=3, 4$, we have the following strong averaged bound.
\begin{lemma}\label{lemma:SecondMomentofCoeffd=3}
Let $d=3$. For $X, Y\geq 1$, we have
\begin{equation}\label{eqn:SecondMomentofCoeffd=3}
\sum_{m\leq  Y}\sum_{n\leq X}|A_F(m, n)|^2\ll_{F, \varepsilon} (XY)^{1+\varepsilon}.
\end{equation}
\end{lemma}
\begin{proof}
See \cite[Lemma 3.2]{LiYoung12} and also \cite[(2.14)]{Qi}.
\end{proof}
\begin{lemma}\label{lemma:SecondMomentofCoeffd=4}
Let $d=4$. For $X, Y\geq 1$, we have
\begin{equation}\label{eqn:SecondMomentofCoeffd=4}
\sum_{m\leq  Y}\sum_{n\leq X}|A_F(1, m, n)|^2\ll_{F, \varepsilon} (XY)^{1+\varepsilon}.
\end{equation}
\end{lemma}
\begin{proof}
See \cite[Lemma 2.2]{ChandeeLi}.
\end{proof}

Since for each prime $p$, $\{\alpha_{F, j}(p)\}_{1\leq  j\leq d}=\{\overline{\alpha_{\widetilde{F}, j}(p)}\}_{1\leq j\leq d}$, we have
$A_F(1, \cdots, 1, m, n)=\overline{A_{\widetilde{F}}(1, \cdots, 1, m, n)}$. 
Hence the above $\ell^2$-norm estimates also hold for the dual form $\widetilde{F}.$

\subsection{Hybrid second moment of $L$-functions}\label{sec:hybridmoment}
For $U\geq 1$ and $K\geq 1$, write $k\sim K$ for $K\leq k<2K$, and define the hybrid second moment
\begin{equation}\label{eqn:hybrid-moment}
 \mathfrak M_F(K, U):=\sum_{k\sim K}\,
 \sideset{}{^*}\sum_{\chi\, (\mathrm{mod}\,k)}
 \int_{-U}^U\left|L\left(\frac12+iu,F\times\chi\right)\right|^2\dd u,
\end{equation}
where $L(s,F\times\chi)$ is the $L$-function associated with $F$ twisted by a primitive Dirichlet character $\chi$ modulo $k$.
\begin{lemma}\label{lemma:hybridmomentGL1}
Let $d\geq3$ be an integer, $U\geq1$, and $K\geq1$.
Then we have
\begin{equation}\label{eqn:BoundMhybrid}
\mathfrak M_F(K, U)\ll_{F, \varepsilon} (KU)^\varepsilon\Big(K^2U+(KU)^{d/2}\Big).
\end{equation}
\end{lemma}
\begin{proof}
By an approximate functional equation, a dyadic partition of unity, and Cauchy--Schwarz, we have
\begin{equation*}
\mathfrak M_F(K,U)
\ll (KU)^\varepsilon\max_{1\ll N\ll (KU)^{d/2+\varepsilon}}\sum_{k\sim K}\,
 \sideset{}{^*}\sum_{\chi\, (\mathrm{mod}\,k)}\int_{-U}^U
\left|\sum_{n\asymp N}\frac{A_F(n)\chi(n)}{n^{1/2+iu}}V\Big(\frac{n}{N}\Big)\right|^2\dd u,
\end{equation*}
where $A_F(n)=A_F(1,\cdots,1,n)$ and $V$ is a smooth function supported on $x\asymp1$ with $V^{(j)}(x)\ll_{F,j}1$. The hybrid large sieve gives
\[
\sum_{k\sim K}\,\sideset{}{^*}\sum_{\chi\, (\mathrm{mod}\,k)}\int_{-U}^U
\left|\sum_{n\asymp N}\frac{A_F(n)\chi(n)}{n^{1/2+iu}}V\Big(\frac{n}{N}\Big)\right|^2\dd u
\ll \Big(K^2U+N\Big)\sum_{n\asymp N}\frac{|A_F(n)|^2}{n}.
\]
By Lemma \ref{lemma:RamanujanBoundonAverage}, the last expression is $O_{F,\varepsilon}((K^2U+N)N^\varepsilon)$. Since $N\ll(KU)^{d/2+\varepsilon}$, this proves \eqref{eqn:BoundMhybrid}.
\end{proof}

\section{Bounding the moments of $L$-functions}\label{sec:boundingL}
Consider the smoothed spectral mean of $L$-functions
\[
 \cM_F^h(T,\Delta):=\sum_{j}\omega_jh_{T,\Delta}(t_j)\left|L\Big(\frac{1}{2}+it_j,F\times\phi_j\Big)\right|^2.
\]
We shall prove the same bound as in Theorem \ref{thm:main} for $\cM_F^h(T,\Delta)$.
By enlarging intervals shorter than $T^\varepsilon$ and subdividing intervals longer than
$T^{1-\varepsilon}$, it is enough to assume $T^\varepsilon\leq \Delta\leq T^{1-\varepsilon}$. 
\subsection{Applying the approximate functional equation}
By Lemma \ref{lemma:AFE}, it suffices to consider the following  spectral mean of the $m,n$-sum over the block $m\asymp M$ and $n\asymp N$ with dyadic parameters $M, N$ with $M^2N\ll T^{d/2+\eps}$:
\begin{equation}\label{eqn:SpectralMeanofBlocks}
\cS_{\pm, v}(N, M)=\sum_{j}\omega_jh_{T,\Delta}(t_j)\left|\sum_{m,n\geq1}\frac{A_{F_\pm}(1,\cdots,1,m,n)\lambda_j(n)}{m\sqrt n}(m^2n)^{\mp it_j}W_{2, v}\left(\frac{m}{M}\right)W_{1, v}\left(\frac{n}{N}\right)\right|^2.
\end{equation}
And we have
\[
\cM_F^h(T,\Delta)\ll T^\varepsilon \sup_{\pm, |v|\leq T^\varepsilon} \sup_{M, N\geq 1\atop M^2N\ll T^{d/2+\eps}}\cS_{\pm, v}(N, M)+O(T^{-2026}).
\]
Here we only consider the $+$ case, since the $-$ case can be treated similarly.
Write $\cS(N, M)=\cS_{+, v}(N, M),$ our goal is to prove 
\begin{equation}\label{eqn:GoalboundSNM}
\cS(N, M)\ll_{F, \varepsilon}T^\varepsilon (T\Delta+T^{d/2}),
\qquad \text{ for } M^2N\ll T^{d/2+\eps}.
\end{equation}
\subsection{Applying spectral twisted large sieve}
For simplicity, we write $W_\ell=W_{\ell, v}$ ($\ell=1, 2$).
Firstly, by using Lemma \ref{lemma:LS2dim} with $b(m, n)=\frac{A_{F}(1,\cdots,1,m,n)}{m\sqrt n}W_2(\frac{m}{M})W_1(\frac{n}{N})$,
note that $\omega_j=t_j^{o(1)}$ and $h_{T,\Delta}(t_j)$ rapid decay for $|t_j-T|\geq \Delta T^{\varepsilon},$
\[
\cS(N, M)\ll_\varepsilon T^\varepsilon(T+N)(\Delta+M)\mathop{\sum\sum}_{m\asymp M, n\asymp N}\frac{|A_F(1,\cdots,1,m,n)|^2}{m^2n}.
\]
Then using Lemma \ref{lemma:SecondMomentofCoeffd=3}, Lemma \ref{lemma:SecondMomentofCoeffd=4} for $d=3, 4$ and Lemma \ref{lemma:RamanujanBoundonAverage} for $d\geq 5$,
\begin{equation}
\cS(N, M)\ll_{F, \varepsilon}T^\varepsilon\begin{cases}
(T+N)(\Delta+M)/M, & \mbox{if } d=3, 4, \\
(T+N)(\Delta+M), & \mbox{if } d\geq 5.
\end{cases}
\end{equation}
Hence we obtain, for all $d\geq 3,$
\begin{equation}\label{eqn:SmallMbound}
\cS(N, M)\ll_{F, \varepsilon} T^\varepsilon(T\Delta+T^{d/2}),
\qquad 
M^2N\ll T^{d/2+\varepsilon}\text{ and } M\geq \sqrt{T}.
\end{equation}

It reminds to consider the range
\begin{equation}\label{range:smallM}
M^2N\ll T^{d/2+\varepsilon}\quad \text{and}\quad M\leq \sqrt{T}.
\end{equation} 
By Cauchy--Schwarz on $m$-sum in the right-hand-side of \eqref{eqn:SpectralMeanofBlocks}, 
\begin{equation}\label{eqn:reducetoS_m}
\cS(N, M)\ll T^\varepsilon\sum_{m\geq 1}\frac{\cS_{m}(N)}{m}\left|W_2\left(\frac{m}{M}\right)\right|^2
\ll T^\varepsilon M^{-1}\sum_{m\asymp M}\cS_{m}(N),
\end{equation}
where
\[
\cS_{m}(N):=\sum_{j}\omega_jh_{T,\Delta}(t_j)\left|\sum_{n\geq1}\frac{A_{F}(1,\cdots,1,m,n)\lambda_j(n)}{\sqrt n}n^{-it_j}W_1\left(\frac{n}{N}\right)\right|^2
\]
We define the Eisenstein contribution corresponding to $\cS_{m}(N)$ by
\begin{equation}\label{eqn:block-Tmn}
\cT_{m}(N)=\frac{1}{\pi}\int_{-\infty}^{\infty}\omega(t)h_{T,\Delta}(t)
\left|\sum_{n\ge1}\frac{A_{F}(1,\cdots,1,m,n)}{\sqrt n}\sigma_{-2it}(n)W_1\left(\frac nN\right)\right|^2\dd t.
\end{equation}
Applying Theorem \ref{thm:special-LS} with
\begin{equation}\label{eqn:a_n=}
 a_n=\frac{A_F(1,\cdots,1,m,n)}{\sqrt n}W_1\left(\frac nN\right),
\end{equation}
we have
\begin{equation}\label{eqn:applyspecialLS}
\cS_{m}(N)+\cT_{m}(N)\ll\cD_{m}(N)+\cP_{m}(N),
\end{equation}
with
\begin{equation}\label{eqn:D_m=}
\cD_{m}(N)\ll T\Delta\sum_{n}\frac{|A_F(1,\cdots,1,m,n)|^2}{n}\left|W_1\left(\frac nN\right)\right|^2,
\end{equation}
By Theorem \ref{thm:special-LS}, the off-diagonal term is bounded by the additive majorant in \eqref{eqn:offdiag-additive}, with  $a_n$ defined in\eqref{eqn:a_n=}.
By \eqref{eqn:reducetoS_m}, \eqref{eqn:applyspecialLS} and the non-negativity of $\cT_{m}(N)$, we have
\begin{equation}\label{eqn:SNMdiag+off}
\cS(N, M)\ll T^\varepsilon M^{-1}\sum_{m\asymp M}\Big(\cD_{m}(N)+\cP_{m}(N)\Big).
\end{equation}

We now estimate the total diagonal term.   By \eqref{eqn:D_m=},
\begin{align*}
\sum_{m\asymp M}\cD_{m}(N)\ll_{F,\varepsilon}\frac{T^{1+\varepsilon}\Delta}{N}\sum_{m\asymp M}\sum_{n\asymp N}|A_F(1,\cdots,1,m,n)|^2.
\end{align*}
To bound the $\ell^2$-norm of the coefficients,  we use Lemma \ref{lemma:SecondMomentofCoeffd=3}, Lemma \ref{lemma:SecondMomentofCoeffd=4} for $d=3, 4$; and use Lemma \ref{lemma:RamanujanBoundonAverage} for $d\geq 5$. In the range of \eqref{range:smallM} and $\Delta\leq T$, we have
\begin{equation}\label{eqn:total-diagonalbound}
M^{-1}\sum_{m\asymp M}\cD_{m}(N)\ll_{F, \varepsilon}
\begin{cases}
T^{1+\varepsilon}\Delta, & \mbox{if } d=3, 4, \\
T^{1+\varepsilon}\Delta M, & \mbox{if } d\geq 5,
\end{cases}
\ll T^\varepsilon(T\Delta+ T^{d/2}).
\end{equation}

\subsection{Reduction of the off-diagonal part}
In the right-hand-side of \eqref{eqn:offdiag-additive}, since $q\ll N/T$, we only need to consider $N\gg T$. Otherwise, the off-diagonal term  $\cP_m(N)$ vanishes.
Let $Q\geq 1$ which will be chosen later. Let $\cP_m^{\leq Q}(N)$ and $\cP_m^{>Q}(N)$ denote, respectively, the contributions of $q\leq Q$ and $q>Q$ to the additive majorant of $\cP_m(N)$ in \eqref{eqn:offdiag-additive}. Thus
\begin{equation}\label{eqn:P-split}
 \cP_m(N)\ll \cP_m^{\leq Q}(N)+\cP_m^{>Q}(N).
\end{equation}
More explicitly, by \eqref{eqn:offdiag-additive}, with \eqref{eqn:a_n=}
\begin{align}\label{eqn:P-small-additive}
\cP_m^{\leq Q}(N):={}&\Delta T\sum_{q\leq Q}\frac1q
 \int_{-\Delta^\eps/\Delta}^{\Delta^\eps/\Delta}
 \sum_{c\ll N/(Tq)}\frac1c
 \sideset{}{^*}\sum_{\alpha\, (\mathrm{mod}\,c)}
 \left|\sum_{n\geq1}a_ne\left(\frac{\alpha n}{c}\right)
 e\left(\frac{nt}{cq}\right)\right|^2\dd t.
\end{align}
For the large $q$ range we apply Lemma \ref{lemma:PADirichlettwist} only after imposing $Q<q$.  It gives
\begin{align}\label{eqn:P-large-multiplicative}
\cP_m^{>Q}(N)\ll{}&\Delta T\sum_{Q<q\ll N/T}\frac1q
 \int_{-\Delta^\eps/\Delta}^{\Delta^\eps/\Delta}
 \sum_{\substack{k,r\geq1\\kr\ll N/(Tq)}}\frac{\sigma_1(r)}{r\varphi(kr)}
 \sum_{h\mid r}h
 \sideset{}{^*}\sum_{\chi\, (\mathrm{mod}\,k)}
 \left|\Theta_m(\chi,h,t;krq,N)\right|^2\dd t,
\end{align}
where
\begin{equation}\label{eqn:Theta-definition}
\Theta_m(\chi,h,t;krq,N)=\sum_{n\ge1}W_1\left(\frac{hn}{N}\right)
 \frac{A_F(1,\ldots,1,m,hn)}{\sqrt{hn}}
 \chi(n)e\left(\frac{hnt}{krq}\right).
\end{equation}
If $Q\geq C_1N/T$ for some large constant $C_1$, $\cP_m^{>Q}(N)=0.$ Hence we only consider $1\leq Q\ll N/T.$

We shall prove the following two propositions which establish the upper bound for the total off-diagonal contribution.
\begin{proposition}\label{prop:BoundP_msmall}
For $d\geq3$ and $1\leq Q\ll N/T$, we have
\begin{equation}\label{eqn:Psmall}
M^{-1}\sum_{m\asymp M}\cP_m^{\leq Q}\left(N\right)\ll_{F, \varepsilon}T^\varepsilon
\begin{cases}
\displaystyle
N+T\Delta Q, & \mbox{if } d=3, 4, \\[3mm]
\displaystyle
(N+T\Delta Q) M, & \mbox{if } d\geq 5.
\end{cases}
\end{equation}
\end{proposition}

\begin{proposition}\label{prop:BoundP_mlarge}
For $d\geq3$ and $1\leq Q\ll N/T$, we have
\begin{equation}\label{eqn:Plarge}
M^{-1}\sum_{m\asymp M}\cP_m^{> Q}(N)\ll_{F, \varepsilon}T^\eps
\begin{cases}
\displaystyle
\frac{N}{ Q}+T\Big(\frac{N}{\Delta Q}\Big)^{d/2-1}, & \mbox{if } d=3, 4, \\[3mm]
\displaystyle
TM \Big(\frac{N}{\Delta Q}\Big)^{d/2-1}, & \mbox{if } d\geq 5.
\end{cases}
\end{equation}
\end{proposition}

\subsection{Proof of Proposition \ref{prop:BoundP_msmall}}
We use the following large sieve inequality \cite[Lemma~3.1]{Young11} to treat the small-$q$ off-diagonal term $\cP_m^{\leq Q}(N)$. 
\begin{lemma}\label{lemma:Youngsieve}
Let $f(y)$ be a continuously differentiable function on $[N, N+M]$ such that $f'$ does not vanish.  Let $X = \sup_{y \in [N, N+M]} \frac{1}{|f'(y)|}$.  Then for any complex numbers $b_m$,
\begin{equation}
\label{eqn:YoungLS}
\int_{-T}^{T}\sum_{b \leq B}\sum_{\substack{x\, (\mathrm{mod}\,b)\\ (x,b) = 1}} \Big|\sum_{N \leq m < N + M} b_m e\big(\frac{xm}{b}\big) e(t f(m)) \Big|^2 \dd t \ll (B^2 T + X) \sum_{N \leq m < N+ M} |b_m|^2.
\end{equation}
\end{lemma}
\begin{proof}
See \cite[Lemma 3.1]{Young11} and also \cite[Lemma 6.1]{Young13}.
\end{proof}
Now we prove Proposition \ref{prop:BoundP_msmall}.
\begin{proof}[Proof of Proposition \ref{prop:BoundP_msmall}]
Since $a_n$ is supported on $n\asymp N$, we split the $c$-sum in
\eqref{eqn:P-small-additive} into dyadic ranges $c\sim C$.  For fixed $q$
and $C$, rescaling the $t$-integral by $cq$ gives
\begin{align*}
\frac1q\int_{-\Delta^\eps/\Delta}^{\Delta^\eps/\Delta}
 \sum_{c\sim C}\frac1c
 \sideset{}{^*}\sum_{\alpha\, (\mathrm{mod}\,c)}
 &\left|\sum_n a_ne\left(\frac{\alpha n}{c}\right)
 e\left(\frac{nt}{cq}\right)\right|^2\dd t\ll
 \int_{-\Delta^\eps/(\Delta Cq)}^{\Delta^\eps/(\Delta Cq)}
 \sum_{c\leq 2C}\,
 \sideset{}{^*}\sum_{\alpha\, (\mathrm{mod}\,c)}
 \left|\sum_n a_ne\left(\frac{\alpha n}{c}\right)e(nt)\right|^2\dd t.
\end{align*}
Applying Lemma \ref{lemma:Youngsieve}, we obtain
\begin{align*}
\frac1q\int_{-\Delta^\eps/\Delta}^{\Delta^\eps/\Delta}
 \sum_{c\sim C}\frac1c
 \sideset{}{^*}\sum_{\alpha\, (\mathrm{mod}\,c)}
 \left|\sum_n a_ne\left(\frac{\alpha n}{c}\right)
 e\left(\frac{nt}{cq}\right)\right|^2\dd t
\ll
 \left(\frac{C\Delta^\eps}{\Delta q}+1\right)
 \sum_{n\asymp N}|a_n|^2.
\end{align*}
Summing over $C\ll N/(Tq)$ and $q\leq Q$, we obtain
\begin{align*}
\cP_m^{\leq Q}(N)
&\ll \Delta T\sum_{q\leq Q}
 \sum_{C\ll N/(Tq)}^{\mathrm{dyadic}}
 \left(\frac{C\Delta^\eps}{\Delta q}+1\right)
 \sum_{n\asymp N}|a_n|^2\\
&\ll (NT)^\varepsilon\bigl(N+\Delta TQ\bigr)
 \sum_{n\asymp N}|a_n|^2.
\end{align*}
By the definition of $a_n$ \eqref{eqn:a_n=} and the bounds for $W_1$,
\[
\sum_{n\asymp N}|a_n|^2\ll T^\varepsilon\sum_{n\asymp N}\frac{|A_F(1,\cdots,1,m,n)|^2}{n}.
\]
Hence we have
\[
\cP_m^{\leq Q}(N)\ll_{\varepsilon}(NT)^\varepsilon
\bigl(N+\Delta TQ\bigr)
\sum_{n\asymp N}\frac{|A_F(1,\cdots,1,m,n)|^2}{n}.
\]
Summing over $m\asymp M$ gives
\[
M^{-1}\sum_{m\asymp M}\cP_m^{\leq Q}(N)\ll_\varepsilon T^\varepsilon
\Big(\frac{1}{M}+\frac{\Delta TQ}{MN}\Big)\sum_{m\asymp M}\sum_{n\asymp N}|A_F(1,\cdots,1,m,n)|^2.
\]
Then we use Lemma \ref{lemma:SecondMomentofCoeffd=3}, Lemma \ref{lemma:SecondMomentofCoeffd=4} for $d=3, 4$; and use Lemma \ref{lemma:RamanujanBoundonAverage} for $d\geq 5$.
It gives
\[
M^{-1}\sum_{m\asymp M}\cP_m^{\leq Q}(N)\ll_{F, \varepsilon}
\begin{cases}
\displaystyle
T^{\varepsilon}\Big(N+T\Delta Q\Big), & \mbox{if } d=3, 4, \\[2mm]
\displaystyle
T^{\varepsilon}\Big(N+T\Delta Q\Big)M, & \mbox{if } d\geq 5,
\end{cases}
\]
which completes the proof.
\end{proof}

\subsection{Proof of Proposition \ref{prop:BoundP_mlarge}}\label{subsec:proofofprop3.2}
We now prove Proposition \ref{prop:BoundP_mlarge}.  We first convert $\Theta_m$ into an integral of an $L$-function by Mellin inversion, and then use Plancherel's formula to reduce its second moment to a hybrid moment of twisted $L$-functions.

\subsubsection{Reduction to the $L$-functions}\label{secsub:reductiontoL}
Let
\begin{equation}\label{eqn:Vt-definition}
 V_t(y)=W_1(y)e\left(\frac{Nty}{krq}\right),
 \qquad
 \wt V_t(s)=\int_0^\infty V_t(y)y^{s-1}\dd y.
\end{equation}
Then
\begin{equation}\label{eqn:Theta-Vt}
\Theta_m(\chi,h,t;krq,N)=\sum_{n\ge1}\frac{A_F(1,\ldots,1,m,hn)\chi(n)}{\sqrt{hn}}V_t\left(\frac{hn}{N}\right).
\end{equation}
Mellin inversion gives
\begin{equation}\label{eqn:Theta-Mellin}
 \Theta_m(\chi,h,t;krq,N)
 =\frac1{2\pi i\sqrt h}\int_{(\sigma)}
 \wt V_t(s)\left(\frac Nh\right)^s
 D_{m,h}\left(\frac12+s,\chi\right)\dd s,
\end{equation}
where $\sigma=3$ and
\begin{equation}\label{eqn:Dmh-definition}
 D_{m,h}(s,\chi)
 =\sum_{n\ge1}\frac{A_F(1,\ldots,1,m,hn)\chi(n)}{n^s}.
\end{equation}
The required properties of $D_{m,h}(s,\chi)$ are established in \S \ref{sec:DirichletSeries}.
By Lemma \ref{lemma:FactorofDirichletseries}, we can shift the line of integration to $\Re(s)=0$ and obtain
\begin{align}\label{eqn:Theta-Mellin2}
 \Theta_m(\chi,h,t;krq,N)
 =\frac{1}{2\pi\sqrt h}\int_{-\infty}^{+\infty}
 \wt V_t(iu)\left(\frac Nh\right)^{iu}
 L\left(\frac12+iu,F\times\chi\right)
 \cH_{m,h}\left(\frac12+iu,\chi\right)\dd u.
\end{align}
Here
\[
 \wt V_t(iu)=\int_0^\infty W_1(y)e\left(\frac{Nty}{krq}\right)y^{-1+iu}\dd y.
\]
The phase function is
$\frac{Nty}{krq}+\frac{u\log y}{2\pi}$.  Since $y\asymp1$,
$|t|\ll T^\varepsilon/\Delta$, and $krq\ll N/T$, repeated integration by parts gives
$\wt V_t(iu)\ll_A T^{-A}$ whenever
$|u|>T^\varepsilon N/(\Delta krq)$. Hence the integral in
\eqref{eqn:Theta-Mellin2} may be truncated at
\begin{equation}\label{eqn:u-truncation}
 |u|\leq U_{krq},\qquad U_{krq}=T^\varepsilon\frac{N}{\Delta krq},
\end{equation}
with an error $O_A(T^{-A})$.

\subsubsection{Applying the Plancherel formula}
Choose $\eta\in C_c^\infty(\mathbb R)$ with $\eta(u)=1$ for $|u|\leq 1$ and $\supp(\eta)\subset[-2,2]$, and set
\begin{align*}
 G(u)={}&\eta\left(\frac{u}{U_{krq}}\right)
 \left(\frac Nh\right)^{iu}
 L\left(\frac12+iu,F\times\chi\right)
 \cH_{m,h}\left(\frac12+iu,\chi\right),\\
 g(x)={}&\frac1{2\pi}\int_{\mathbb R}G(u)e^{iux}\dd u.
\end{align*}
By \eqref{eqn:Theta-Mellin2} and \eqref{eqn:u-truncation},
\[
 \Theta_m(\chi,h,t;krq,N)
 =\frac{1}{2\pi\sqrt h}\int_{\mathbb R}\wt V_t(iu)G(u)\dd u
 +O_A(T^{-A}).
\]
Inserting the definition of $\wt V_t$ and changing the order of integration gives
\begin{equation}\label{eqn:Theta-Fourier-form}
 \Theta_m(\chi,h,t;krq,N)
 =\Theta_m^{\sharp}(\chi,h,t;krq,N)
 +O_A(T^{-A}).
\end{equation}
with
\[
\Theta_m^{\sharp}(\chi,h,t;krq,N)=\frac1{\sqrt h}\int_0^\infty
 W_1(y)g(\log y)e\left(\frac{Nty}{krq}\right)\frac{\dd y}{y}.
\]
Applying Fourier Plancherel in $t$, followed by Plancherel in the logarithmic variable, gives
\begin{align*}
 \int_{-\Delta^\eps/\Delta}^{\Delta^\eps/\Delta}|\Theta_m|^2\dd t&\ll \int_{\mathbb{R}}|\Theta_m^{\sharp}|^2\dd t+O_A(T^{-A})
 \ll\frac{krq}{hN}
 \int_0^\infty|W(y)|^2|g(\log y)|^2\frac{\dd y}{y^2}+O_A(T^{-A})\\
 &\ll\frac{krq}{hN}\int_{\mathbb R}|g(x)|^2\dd x+O_A(T^{-A})=\frac{krq}{2\pi hN}\int_{\mathbb R}|G(u)|^2\dd u+O_A(T^{-A}).
\end{align*}
Therefore
\begin{align}
\int_{-\Delta^\eps/\Delta}^{\Delta^\eps/\Delta}&
 |\Theta_m(\chi,h,t;krq,N)|^2\dd t\nonumber\\
 &\quad\ll\frac{krq}{hN}
 \int_{|u|\leq2U_{krq}}
 \left|L\left(\frac12+iu,F\times\chi\right)\right|^2
 \left|\cH_{m,h}\left(\frac12+iu,\chi\right)\right|^2\dd u
 +O_A(T^{-A}).
 \label{eqn:t-Plancherel-H}
\end{align}
Substituting \eqref{eqn:t-Plancherel-H} into the restricted large $q$ majorant
\eqref{eqn:P-large-multiplicative}, cancelling the factors $q$ and $h$, and using
$k\sigma_1(r)/\varphi(kr)\ll_\varepsilon(kr)^\varepsilon$, we obtain
\begin{align}\label{eqn:P-to-hybrid1}
\cP_m^{>Q}(N)\ll_{\eps}(NT)^\eps\frac{\Delta T}{N}
\sum_{Q<q\ll N/T}&\sum_{\substack{k,r\geq1\\kr\ll N/(Tq)}}
\sum_{h\mid r}\nonumber\\
\sideset{}{^*}\sum_{\chi\, (\mathrm{mod}\,k)}
\int_{|u|\leq T^\varepsilon N/(\Delta krq)}&
\left|L\left(\frac12+iu,F\times\chi\right)\right|^2
\left|\cH_{m,h}\left(\frac12+iu,\chi\right)\right|^2\dd u
+O_A(T^{-A}).
\end{align}
\subsubsection{Bounding hybrid moments}
Summing over $m\asymp M$, writing $r$ to $rh$ and then taking the dyadic partitions over $k, r, h$-sums,
we arrive at
\begin{multline}\label{eqn:dyadicblockforPlarge}
M^{-1}\sum_{m\asymp M}\cP_m^{>Q}(N)\ll_{\eps}T^\eps\frac{\Delta T}{MN}
\sum_{Q<q\ll N/T}\sum_{\substack{K, R, H\geq1\\ KRH\ll N/(Tq)}}^{\dyadic}R \cdot\sum_{k\sim K}
\\
\sideset{}{^*}\sum_{\chi\, (\mathrm{mod}\,k)}
\int_{|u|\leq T^\varepsilon N/(\Delta KRHq)}
\left|L\left(\frac12+iu,F\times\chi\right)\right|^2
\sum_{m\sim M}\sum_{h\sim H}\left|\cH_{m,h}\left(\frac12+iu,\chi\right)\right|^2\dd u.
\end{multline}
For $d=3, 4$, using Lemma \ref{lemma:BoundcHaverage},
\begin{align*}
M^{-1}\sum_{m\asymp M}\cP_m^{>Q}(N)\ll_{\eps}T^\eps\frac{\Delta T}{N}
\sum_{Q<q\ll N/T}\sum_{\substack{K, R, H\geq1\\ KRH\ll N/(Tq)}}^{\dyadic}RH
\cdot \mathfrak M_F\left(K,T^\varepsilon\frac{N}{\Delta KRHq}\right),
\end{align*}
where $\mathfrak M_F $ is the hybrid second moment of $L$-function defined by \eqref{eqn:hybrid-moment}.
Then using Lemma \ref{lemma:hybridmomentGL1}, we have
\begin{align}\label{eqn:boundPlarge34}
M^{-1}\sum_{m\asymp M}\cP_m^{>Q}(N)
&\ll_{F, \eps}T^\eps\frac{\Delta T }{N}
\sum_{Q<q\ll N/T}\sum_{\substack{K, R, H\geq1\\ KRH\ll N/(Tq)}}^{\dyadic}\notag\\
&\hspace{14em}RH \cdot \left(K^2\cdot\frac{N}{\Delta KRHq}+\Big(K\cdot\frac{N}{\Delta KRHq}\Big)^{d/2}\right)\notag\\
&\ll_{F, \eps}T^\eps\frac{\Delta T}{N}
\sum_{Q<q\ll N/T}\left(\frac{N^2}{\Delta T q^2}+\Big(\frac{N}{\Delta q}\Big)^{d/2}\right)\notag\\
&\ll_{F, \eps}T^\eps\left(\frac{N}{ Q}+T\Big(\frac{N}{\Delta Q}\Big)^{d/2-1}\right), \qquad (d=3, 4).
\end{align}
For $d\geq 5$, using Lemma \ref{lemma:BoundcHaverage} on the right-hand-side of \eqref{eqn:dyadicblockforPlarge}
\begin{align*}
M^{-1}\sum_{m\asymp M}\cP_m^{>Q}(N)\ll_{\eps}T^\eps\frac{\Delta T M}{N}
\sum_{Q<q\ll N/T}\sum_{\substack{K, R, H\geq1\\ KRH\ll N/(Tq)}}^{\dyadic}RH
\cdot \mathfrak M_F\left(K,T^\varepsilon\frac{N}{\Delta KRHq}\right).
\end{align*}
Then using Lemma \ref{lemma:hybridmomentGL1}, we have
\begin{align}\label{eqn:boundPlargegeq5}
M^{-1}\sum_{m\asymp M}\cP_m^{>Q}(N)&\ll_{F,\eps}T^\eps\frac{\Delta T M}{N}
\sum_{Q<q\ll N/T}\sum_{\substack{K, R, H\geq1\\ KRH\ll N/(Tq)}}^{\dyadic}RH \cdot \Big(K\cdot\frac{N}{\Delta KRHq}\Big)^{d/2}\notag\\
&\ll_{F, \eps}T^{1+\eps} M \Big(\frac{N}{\Delta Q}\Big)^{d/2-1}, \qquad (d\geq 5).
\end{align}
Combining \eqref{eqn:boundPlarge34} and \eqref{eqn:boundPlargegeq5} proves Proposition \ref{prop:BoundP_mlarge}.

\subsection{Proof of Theorem \ref{thm:main}}\label{sec:proof-main}
Note that the dyadic parameters $M$ and $N$ are in \eqref{range:smallM} and $N\gg T.$
We first consider $d=3,4$. If $N \ll \Delta T$, we take $Q=1$. By Proposition \ref{prop:BoundP_msmall}, Proposition \ref{prop:BoundP_mlarge} and \eqref{eqn:P-split},
\begin{align*}
M^{-1}\sum_{m\asymp M}\cP_m(N)
&\ll_{F,\varepsilon}T^\varepsilon\left(N+T\Delta+T\left(\frac{N}{\Delta}\right)^{d/2-1}
\right)\\
&\ll_{F,\varepsilon}T^\varepsilon
\left(T\Delta+T^{d/2}\right).
\end{align*}
If $N\gg \Delta T$, we take
$
Q\asymp \frac{N}{\Delta T}.
$
By Proposition \ref{prop:BoundP_msmall}, Proposition \ref{prop:BoundP_mlarge} and \eqref{eqn:P-split},
\begin{align*}
M^{-1}\sum_{m\asymp M}\cP_m(N)
&\ll_{F,\varepsilon}T^\varepsilon\left(N+T\Delta+T^{d/2}\right)\\
&\ll_{F,\varepsilon}T^\varepsilon\Big(T\Delta+T^{d/2}\Big),
\qquad (d=3,4).
\end{align*}

Now we consider $d\geq5$. If
$
N\ll \Delta T M^{-2/(d-2)},
$
we take $Q=1$. Using Propositions \ref{prop:BoundP_msmall} and \ref{prop:BoundP_mlarge}, together with $M\ll \sqrt{T}$, we obtain
\begin{align*}
M^{-1}\sum_{m\asymp M}\cP_m(N)
\ll_{F,\varepsilon}
T^\varepsilon M\left(N+T\Delta+T\left(\frac{N}{\Delta}\right)^{d/2-1}
\right)
\ll_{F,\varepsilon}T^\varepsilon
\left(T^{3/2}\Delta+T^{d/2}\right)\ll T^{d/2+\varepsilon}.
\end{align*}
Suppose now that
\[
N\gg \Delta T M^{-2/(d-2)}
\qquad\text{and}\qquad
M^{2/(d-2)}\ll \Delta.
\]
We take
$
Q\asymp \frac{NM^{2/(d-2)}}{\Delta T}.
$
Then $1\ll Q\ll N/T$. Hence using Propositions \ref{prop:BoundP_msmall} and \ref{prop:BoundP_mlarge},
\begin{align*}
M^{-1}\sum_{m\asymp M}\cP_m(N)
&\ll_{F,\varepsilon}T^\varepsilon
\left(NM
+NM^{1+2/(d-2)}
+T^{d/2}
\right)\\
&\ll_{F,\varepsilon} T^{d/2+\varepsilon},
\qquad (d\geq5).
\end{align*}
It remains to consider $M^{2/(d-2)}\gg \Delta$. We take
$
Q=C_1\frac{N}{T},
$
where $C_1$ is the fixed sufficiently large constant in Proposition \ref{prop:BoundP_mlarge}. The large-$q$ contribution then vanishes, while Proposition \ref{prop:BoundP_msmall} gives
\begin{align*}
M^{-1}\sum_{m\asymp M}\cP_m(N)
&\ll_{F,\varepsilon}T^\varepsilon
\Delta MN
\ll_{F,\varepsilon}T^\varepsilon
 M^{1+2/(d-2)}N
\ll_{F,\varepsilon}T^{d/2+\varepsilon}.
\end{align*}
Therefore, for every dyadic block in \eqref{range:smallM},
\begin{equation}\label{eqn:total-offbound}
M^{-1}\sum_{m\asymp M}\cP_m(N)
\ll_{F,\varepsilon}T^\eps(T\Delta+T^{d/2}),\qquad d\geq3.
\end{equation}
Combining \eqref{eqn:SNMdiag+off}, \eqref{eqn:total-diagonalbound} and \eqref{eqn:total-offbound}, we have, under \eqref{range:smallM},
\[
\mathcal{S}(N, M)\ll_{F,\varepsilon}T^\eps(T\Delta+T^{d/2}),  \qquad d\geq3.
\]
Together with \eqref{eqn:SmallMbound}, we achieve \eqref{eqn:GoalboundSNM}.
This completes the proof of Theroem \ref{thm:main}.

\section{Analysis of the Dirichlet series $D_{m,h}(s,\chi)$}\label{sec:DirichletSeries}
In the proof of Theorem \ref{thm:main}, we encounter the following Dirichlet series
\begin{equation}\label{eqn:Dmh-definitionagain}
 D_{m,h}(s,\chi)
 =\sum_{n\ge1}\frac{A_F(1,\cdots,1,m,hn)\chi(n)}{n^s}, \qquad \Re(s)\geq 3,
\end{equation}
which was first introduced in \S \ref{secsub:reductiontoL}. In this section, we analyze its analytic properties, including
the factorization, analytic continuation, and upper bounds.

First, we recall the relation between the standard Fourier coefficients and the Satake parameters; see \cite{CasselmanShalika}. By the local
Euler factor of the standard $L$-function,
\begin{equation}\label{eqn:local-Euler-factoridentity}
 \sum_{\nu\geq0}
 A_F(1,\cdots,1,p^\nu)X^\nu
 =
 \prod_{\ell=1}^{d}
 \bigl(1-\alpha_{F,\ell}(p)X\bigr)^{-1}.
\end{equation}
Expanding every factor on the right hand side as a geometric
series, we have
\begin{align}
\prod_{\ell=1}^{d}\bigl(1-\alpha_{F,\ell}(p)X\bigr)^{-1}
&=\sum_{\nu\geq 0}\mathfrak h_\nu(p)X^\nu,
\label{eqn:local-Euler-factorgeoseries}
\end{align}
where
\begin{equation}\label{eqn:h_kdefine}
\mathfrak h_k(p):=\sum_{\substack{\nu_1,\cdots,\nu_d\geq0\\\nu_1+\cdots+\nu_d=k}}\prod_{\ell=1}^{d} \alpha_{F,\ell}(p)^{\nu_\ell},\qquad (k\geq0),
\qquad
\mathfrak h_k(p):=0, \qquad (k<0).
\end{equation}
Indeed, by comparing the coefficient of $X^\nu$ in \eqref{eqn:local-Euler-factoridentity} and \eqref{eqn:local-Euler-factorgeoseries}, we obtain
\begin{equation}\label{eqn:A_F=h_k}
 A_F(1,\cdots,1,p^\nu) =\mathfrak h_\nu(p).
\end{equation}
We also write
\begin{equation}\label{eqn:local-Euler-factoridentity2}
\prod_{\ell=1}^{d}\bigl(1-\alpha_{F,\ell}(p)X\bigr) =\sum_{r=0}^{d}(-1)^r\mathfrak e_r(p)X^r,
\end{equation}
where
\begin{equation}\label{eqn:e_kdefine}
\mathfrak e_r(p)
:=\sum_{1\leq i_1<\cdots<i_r\leq d}\alpha_{F,i_1}(p)\cdots\alpha_{F,i_r}(p),\quad(1\leq r\leq d),
\qquad
\mathfrak e_0(p):=1.
\end{equation}
By \eqref{eqn:local-Euler-factoridentity} and \eqref{eqn:local-Euler-factoridentity2}, we have, for $k\geq 1$,
\begin{equation}\label{eqn:sume_rh_k-r=0}
\sum_{r=0}^{\min(d,k)}(-1)^r\mathfrak e_r(p)\mathfrak h_{k-r}(p)=0.
\end{equation}
Moreover, by the definitions in \eqref{eqn:h_kdefine} and \eqref{eqn:e_kdefine}, we have
\begin{equation}\label{eqn:h-local-bound}
|\mathfrak h_k(p)|\leq\binom{k+d-1}{d-1}p^{k\theta_d}\ll_d(1+k)^{d-1}p^{k\theta_d},
\end{equation}
and
\begin{equation}\label{eqn:e-local-bound}
|\mathfrak e_r(p)|\leq\binom{d}{r}p^{r\theta_d}.
\end{equation}

\begin{lemma}\label{lemma:FactorofDirichletseries}
Let $\chi$ be a primitive Dirichlet character modulo $k$. Let $m,h\geq1$, and let $D_{m,h}(s,\chi)$ be defined by \eqref{eqn:Dmh-definitionagain}. Then, for $\Re(s)\gg 1$,
\begin{equation}\label{eqn:D=LH}
D_{m,h}(s,\chi)=L(s, F\times \chi)\mathcal{H}_{m,h}(s, \chi),
\end{equation}
where
\[
\mathcal{H}_{m,h}(s, \chi)=\prod_{p\mid mh}\mathcal{H}_{p; v_p(m), v_p(h)}\big(\chi(p)p^{-s}\big),
\]
with
\begin{align}\label{eqn:cHpdefine}
\mathcal H_{p;a,b}(X):=\sum_{j=0}^{d-1}
\sum_{r=0}^{j}(-1)^r\mathfrak e_r(p)
\Bigl(\mathfrak h_a(p)\mathfrak h_{a+b+j-r}(p)-\mathfrak h_{a-1}(p)\mathfrak h_{a+b+j-r+1}(p)\Bigr)X^j,
\end{align}
for $a,b\geq0$.
Moreover, $D_{m,h}(s,\chi)$ has an entire continuation to the whole complex plane.
For any $\varepsilon>0$, uniformly for $u\in \mathbb{R}$ and $\sigma>\theta_d+\varepsilon$, we have
\begin{equation}\label{eqn:cHbound}
\mathcal{H}_{m,h}(\sigma+iu, \chi)\ll_{F, \varepsilon}m^{2\theta_d}h^{\theta_d}(mh)^\varepsilon.
\end{equation}
\end{lemma}

\begin{proof}
We start from the Hecke relation in the last two variables:
\begin{equation*}\label{eqn:global-Hecke-relation}
A_F(1,\cdots,1,a)A_F(1,\cdots,1,b)=
\sum_{\ell\mid(a,b)}A_F\left(1,\cdots,1,\ell,\frac{ab}{\ell^2}\right).
\end{equation*}
By M\"obius inversion,
\begin{equation*}\label{eqn:two-index-Mobius-formula}
A_F(1,\cdots,1,m,n)=\sum_{q\mid m}\mu(q)A_F\left(1,\cdots,1,\frac{m}{q}\right)A_F(1,\cdots,1,mnq).
\end{equation*}
Hence we have
\begin{align*}\label{eqn:two-index-prime-Hecke}
A_F(1,\cdots,1,p^a,p^{b+\nu})
=A_F(1,\cdots&,1,p^a)A_F(1,\cdots,1,p^{a+b+\nu})\\
&-A_F(1,\cdots,1,p^{a-1})A_F(1,\cdots,1,p^{a+b+\nu+1}),
\end{align*}
where the second term is understood to be zero when $a=0$. By \eqref{eqn:A_F=h_k}, we have
\begin{equation}\label{eqn:A-two-index-alpha-relation}
A_F(1,\cdots,1,p^a,p^{b+\nu})
=\mathfrak h_a(p)\mathfrak h_{a+b+\nu}(p)
-\mathfrak h_{a-1}(p)\mathfrak h_{a+b+\nu+1}(p).
\end{equation}
By the Hecke relations, equivalently by multiplicativity, we have, for $\Re(s)\gg 1$,
\begin{align*}
D_{m,h}(s,\chi)=\prod_{p}\Big(\sum_{v\geq 0}A_F(1, \cdots, 1, p^{v_p(m)}, p^{v_p(h)+v})(\chi(p)p^{-s})^{v}\Big),
\end{align*}
and
\begin{align*}
L(s,F\times\chi)=\prod_{p}\Big(\sum_{v\geq 0}A_F(1, \cdots, 1, p^{v})(\chi(p)p^{-s})^{v}\Big).
\end{align*}
We can write
\[
D_{m,h}(s,\chi)=L(s,F\times\chi)\mathcal{H}_{m,h}(s, \chi)
\]
with
\begin{multline}\label{eqn:cHprimeproduct}
\mathcal{H}_{m,h}(s, \chi)=\prod_{p}\Big(\sum_{v\geq 0}A_F(1, \cdots, 1, p^{v_p(m)}, p^{v_p(h)+v})(\chi(p)p^{-s})^{v}\Big)\\
\times \Big(\sum_{v\geq 0}A_F(1, \cdots, 1, p^{v})(\chi(p)p^{-s})^{v}\Big)^{-1}.
\end{multline}
By \eqref{eqn:local-Euler-factoridentity}, \eqref{eqn:local-Euler-factoridentity2},
and \eqref{eqn:A-two-index-alpha-relation}, the local factor of $\mathcal{H}_{m,h}(s, \chi)$ at $p$, with $a=v_p(m)$ and $b=v_p(h)$, is
\begin{align}\label{eqn:H_p=}
\mathcal H_{p;a,b}(X)=
\left(\sum_{r=0}^{d}(-1)^r\mathfrak e_r(p)X^r\right)\sum_{\nu\geq0}\Bigl(\mathfrak h_a(p)\mathfrak h_{a+b+\nu}(p)
-\mathfrak h_{a-1}(p)\mathfrak h_{a+b+\nu+1}(p)
\Bigr)X^\nu.
\end{align}
Collecting equal powers of $X$, we find that the coefficient of $X^j$ on the right-hand side of
\eqref{eqn:H_p=} is
\begin{align}\label{eqn:local-series-coefficient}
\sum_{r=0}^{\min(d,j)}(-1)^r\mathfrak e_r(p)
\Bigl(\mathfrak h_a(p)\mathfrak h_{a+b+j-r}(p)
-\mathfrak h_{a-1}(p)\mathfrak h_{a+b+j-r+1}(p)\Bigr).
\end{align}
If $j\geq d$, then $\min(d,j)=d$. The first part of
\eqref{eqn:local-series-coefficient} is
\[
\mathfrak h_a(p)\sum_{r=0}^{d}(-1)^r\mathfrak e_r(p)\mathfrak h_{a+b+j-r}(p),
\]
which vanishes by \eqref{eqn:sume_rh_k-r=0}. Similarly, the second part also vanishes.
Therefore every coefficient of degree $j\geq d$ vanishes.
For $0\leq j\leq d-1$, the coefficient is exactly the coefficient appearing in \eqref{eqn:cHpdefine}.
Moreover, if $a=b=0$,  by \eqref{eqn:local-Euler-factoridentity} and \eqref{eqn:local-Euler-factoridentity2}, we have
\[
\mathcal H_{p;0,0}(X)=\left(\sum_{r=0}^{d}(-1)^r\mathfrak e_r(p)X^r\right)\left(\sum_{\nu\geq0}\mathfrak h_{\nu}(p)X^\nu\right)=1.
\]
This completes the proof of factorization \eqref{eqn:D=LH}.

Every factor $\mathcal H_{p;a,b}\bigl(\chi(p)p^{-s}\bigr)$ is a polynomial in $\chi(p)p^{-s}$, and hence is entire in $s$. Since the product over $p\mid mh$ is finite, $\mathcal H_{m,h}(s,\chi)$ is entire.
The standard twist $L$-function $L(s,F\times\chi)$ is also entire. Therefore \eqref{eqn:D=LH} gives an entire continuation of
\(D_{m,h}(s,\chi)\) to the whole complex plane.

For $0\leq j\leq d-1$, by \eqref{eqn:h-local-bound} and \eqref{eqn:e-local-bound}, the coefficient of $X^j$ in $\mathcal H_{p;a,b}(X)$ is bounded by
\begin{align}
\sum_{r=0}^{j}|\mathfrak e_r(p)|\Bigl(|\mathfrak h_a(p)\mathfrak h_{a+b+j-r}(p)|
&+|\mathfrak h_{a-1}(p)\mathfrak h_{a+b+j-r+1}(p)|
\Bigr)\nonumber\\
&\ll_d(1+a+b)^{2d-2}p^{(2a+b+j)\theta_d}.
\label{eqn:local-H-coefficient-bound-alpha}
\end{align}
We choose $X=\chi(p)p^{-s}$ and $|X|\leq p^{-\Re(s)}.$
Let $s=\sigma+iu$, with
\[
 \sigma>\theta_d+\varepsilon.
\]
We obtain
\begin{align}
\left|\mathcal H_{p;a,b}\bigl(\chi(p)p^{-\sigma-iu}\bigr)\right|
&\ll_d(1+a+b)^{2d-2}p^{(2a+b)\theta_d}
\sum_{j=0}^{d-1}p^{-j(\sigma-\theta_d)}\nonumber\\
&\ll_{d,\varepsilon}(1+a+b)^{2d-2}p^{(2a+b)\theta_d}.
\label{eqn:local-H-final-bound-alpha}
\end{align}
Multiplying over $p\mid mh$, with
$a=v_p(m), b=v_p(h),$ gives
\begin{align}
 |\mathcal H_{m,h}(\sigma+iu,\chi)|
 &\leq C_{F,\varepsilon}^{\omega(mh)}m^{2\theta_d}h^{\theta_d}
 \prod_{p\mid mh}
 \bigl(1+v_p(m)+v_p(h)\bigr)^{2d-2}
\nonumber\\
 &\ll_{F,\varepsilon}
 m^{2\theta_d}h^{\theta_d}(mh)^\varepsilon.
\end{align}
This proves \eqref{eqn:cHbound}.
\end{proof}
In fact, we can write the coefficients in the polynomial \eqref{eqn:H_p=} in terms of $A_F(\cdot)$.
For example, when $d=3$, by definition \eqref{eqn:e_kdefine},
\begin{align*}
  \mathfrak e_1(p) &=\alpha_{F,1}(p)+\alpha_{F,2}(p)+\alpha_{F,3}(p)=A_F(1, p),\\
  \mathfrak e_2(p) &=\alpha_{F,1}(p)\alpha_{F,2}(p)+\alpha_{F,2}(p)\alpha_{F,3}(p)+\alpha_{F,3}(p)\alpha_{F,1}(p)=A_F(p, 1).
\end{align*}
Together with \eqref{eqn:A-two-index-alpha-relation}, equation \eqref{eqn:H_p=} becomes
\begin{align*}
\cH_{p; a, b}(X)=A_F&(p^a, p^b)+\Big(A_F(p^a, p^{b+1})-A_F(1, p)A_F(p^a, p^b)\Big)X\nonumber\\
+&\Big(A_F(p^a, p^{b+2})-A_F(1, p)A_F(p^a, p^{b+1})+A_F(p, 1)A_F(p^a, p^b)\Big)X^2.
\end{align*}
By the $\GL(3)$ Hecke relation
\begin{equation}\label{eqn:GL3Heckerelation}
A_F(1, r)A_F(m, n)=\sum_{\substack{abc=r\\a\mid m,\,b\mid n}}A_F\Big(\frac{mb}{a}, \frac{nc}{b}\Big),
\end{equation}
and its dual formula,
we have
\begin{align}\label{eqn:cHX(d=3)}
\cH_{p; a, b}(X)=A_F&(p^a, p^b)-\Big(A_F(p^{a-1}, p^{b})+A_F(p^{a+1}, p^{b-1})\Big)X+
A_F(p^a, p^{b-1})X^2,
\end{align}
where $A_F(p^a,p^b)=0$ if $a<0$ or $b<0$.
Using the multiplicative property of $A_F(\cdot)$, we have
\begin{equation}\label{eqn:cHexplicitd=3}
\cH_{m, h}(s, \chi)=\sum_{\substack{\delta \mid \rad(m)\\\ell e\mid \rad(h)\\\delta, \ell, e \text{ pairwise coprime}}}
\mu(\delta)\mu(\ell)A_F\Big(\frac{m\ell}{\delta}, \frac{h}{\ell e}\Big)\,\frac{\chi(\delta \ell e^2)}{(\delta \ell e^2)^s},
\end{equation}
where $\rad(m)=\prod_{p\mid m}p.$

For $d\geq4$, obtaining an explicit expression of the form \eqref{eqn:cHexplicitd=3} for $\mathcal H_{m,h}(1/2+iu,\chi)$ becomes more complicated. However, we can prove an upper bound in terms of the Fourier coefficients $A_F(\cdot)$, which is stronger than the pointwise bound \eqref{eqn:cHbound}.

\begin{lemma}\label{lemma:BoundcHbycoeff}
Let $d\geq 3$. Then for $m, h\geq 1$ and $u\in \mathbb{R}$, we have
\begin{equation}\label{eqn:cHboundbycoeff}
\left|\mathcal H_{m,h}\Big(\frac{1}{2}+iu,\chi\Big)\right|^2\ll_{F, \varepsilon}(mh)^\varepsilon\sum_{\ell \mid\rad(mh)^{d-1}}\frac{|A_F(1,\cdots,1,m, h\ell)|^2}{\ell}.
\end{equation}
\end{lemma}
\begin{proof}
By \eqref{eqn:H_p=} and \eqref{eqn:A-two-index-alpha-relation}, the local factor of $\mathcal H_{m,h}$ at prime $p$ is 
\begin{align*}
\cH_{p;a,b}(X)
&=\sum_{j=0}^{d-1}\sum_{r=0}^{j}(-1)^r\mathfrak e_r(p)
A_F(1,\ldots,1,p^a,p^{b+j-r})X^j\\
&=\sum_{\nu=0}^{d-1}A_F(1,\ldots,1,p^a,p^{b+\nu})X^\nu
\sum_{r=0}^{d-1-\nu}(-1)^r\mathfrak e_r(p)X^r.
\end{align*}
Here $a=v_p(m)$, $b=v_p(h)$, and $X=\chi(p)p^{-s}$.
By the multiplicative property of $A_F(\cdot)$, we have
\begin{equation}\label{eqn:cH=coefficients}
\mathcal H_{m,h}(s, \chi)
=\sum_{\ell\mid \rad(mh)^{d-1}}\frac{A_F(1,\cdots, 1, m, h\ell)\chi(\ell)}{\ell^s}
\prod_{p\mid mh}\left(\sum_{r=0}^{d-1-v_p(\ell)}(-1)^r\mathfrak{e}_r(p)(\chi(p)p^{-s})^r\right),
\end{equation}
Let $s=1/2+iu$. Applying Cauchy--Schwarz, we obtain
\begin{multline}\label{eqn:cHCauchySchwarz}
\left|\mathcal H_{m,h}\Big(\frac{1}{2}+iu,\chi\Big)\right|^2
\leq \left(\sum_{\ell\mid \rad(mh)^{d-1}}\frac{|A_F(1,\cdots, 1, m, h\ell)|^2}{\ell}\right)\\\times
\left(\sum_{\ell\mid \rad(mh)^{d-1}}\left|\prod_{p\mid mh}\left(\sum_{r=0}^{d-1-v_p(\ell)}(-1)^r\mathfrak{e}_r(p)(\chi(p)p^{-(1/2+iu)})^r\right)\right|^2\right).
\end{multline}
Using \eqref{eqn:e-local-bound}, at each prime $p\mid mh$,
\begin{align*}
\left|\sum_{r=0}^{d-1-v_p(\ell)}(-1)^r\mathfrak e_r(p)
 (\chi(p)p^{-(1/2+iu)})^r\right|
&\quad\leq\sum_{r=0}^{d-1-v_p(\ell)}|\mathfrak e_r(p)|p^{-r/2}
\leq\sum_{r=0}^{d-1}\binom{d}{r}p^{-r(1/2-\theta_d)}\\
&\quad\leq\left(1+p^{-(1/2-\theta_d)}\right)^d.
\end{align*}
Hence the second term in the right-hand side of \eqref{eqn:cHCauchySchwarz} is
\[
\leq \sum_{\ell\mid \rad(mh)^{d-1}}\prod_{p\mid mh}\Big(1+p^{-(1/2-\theta_d)}\Big)^{2d}
\leq \prod_{p\mid mh}d\Big(1+p^{-(1/2-\theta_d)}\Big)^{2d}
\ll_{d,\varepsilon}\prod_{p\mid mh}p^\varepsilon\ll (mh)^\varepsilon.
\]
This completes the proof of Lemma \ref{lemma:BoundcHbycoeff}.
\end{proof}

\begin{lemma}\label{lemma:BoundcHaverage}
Let $d\geq 3$. Then for $M, H\geq 1$ and $u\in \mathbb{R}$, we have
\begin{equation}\label{eqn:cHboundbycoeff}
\sum_{m\leq M}\sum_{h\leq H}\left|\mathcal H_{m,h}\Big(\frac{1}{2}+iu,\chi\Big)\right|^2\ll_{F, \varepsilon}(MH)^\varepsilon
\begin{cases}
MH, & \mbox{if } d=3, 4,\\
M^2H, & \mbox{if } d\geq 5.
\end{cases}
\end{equation}
\end{lemma}
\begin{proof}
By Lemma \ref{lemma:BoundcHbycoeff}, we have
\begin{align*}
\sum_{m\leq M}\sum_{h\leq H}\left|\mathcal H_{m,h}\Big(\frac{1}{2}+iu,\chi\Big)\right|^2&
\ll_{F, \varepsilon} (MH)^\varepsilon\sum_{m\leq M}\sum_{h\leq H}\sum_{\ell\mid\rad(mh)^{d-1} }
\frac{|A_F(1,\cdots,1,m, h\ell)|^2}{\ell}\\
& \ll_{F, \varepsilon}(MH)^\varepsilon\sum_{L\ll (MH)^{d-1}}^{\dyadic}\frac{1}{L}
\sum_{\ell\sim L}\sum_{m\leq M}\sum_{h\leq H}|A_F(1,\cdots,1,m, h\ell)|^2.
\end{align*}
Applying Lemma \ref{lemma:SecondMomentofCoeffd=3} and Lemma \ref{lemma:SecondMomentofCoeffd=4} for $d=3, 4$ respectively and Lemma \ref{lemma:RamanujanBoundonAverage} for $d\geq 5$ completes the proof.
\end{proof}

\section*{Acknowledgements}
This work was initiated during the author's visit to the Alfr\'ed R\'enyi Institute of Mathematics. 
He is grateful to the Institute and the Erd\H{o}s Center for their hospitality and for providing an excellent research environment.

\section*{AI disclosure}
The author used ChatGPT to assist with the proof of Lemma \ref{lemma:FactorofDirichletseries} and to improve the exposition of the paper. The author takes full
responsibility for the content of this paper.

\end{document}